\documentclass[11pt]{amsart}
\usepackage{amsthm,amssymb}
\usepackage{mathtools}
\usepackage{lmodern}
\usepackage[colorlinks=true,linkcolor=blue,citecolor=blue,urlcolor=blue]{hyperref}
\usepackage[margin=1in]{geometry}
\usepackage{tikz-cd}
\usetikzlibrary{arrows.meta}
\usepackage{longtable}

\newcommand{\C}{\mathbb{C}}
\newcommand{\Q}{\mathbb{Q}}
\newcommand{\R}{\mathbb{R}}
\newcommand{\Z}{\mathbb{Z}}
\newcommand{\p}{\mathbb{P}}
\newcommand{\CP}{\mathbb{C}P}
\newcommand{\F}{\mathbb{F}}
\newcommand{\OO}{\mathcal{O}}
\newcommand{\MM}{\mathcal{M}}

\def\mcal{\mathcal}

\newtheorem{theorem}{Theorem}[section]
\newtheorem{thmx}{Theorem}

\newtheorem{corx}[thmx]{Corollary}
\newtheorem{lemma}[theorem]{Lemma}
\newtheorem{proposition}[theorem]{Proposition}

\newtheorem{corollary}[theorem]{Corollary}

\newtheorem*{question}{Question}

\theoremstyle{definition}
\newtheorem{example}[theorem]{Example}

\newtheorem{remark}[theorem]{Remark}

\numberwithin{equation}{section}

\newcommand{\Ham}{\mathrm{Ham}}
\newcommand{\Symp}{\mathrm{Symp}}
\newcommand{\Aut}{\mathrm{Aut}}
\newcommand{\Pic}{\mathrm{Pic}}
\newcommand{\Sym}{\operatorname{Sym}}
\newcommand{\Amp}{\mathrm{Amp}}
\newcommand{\Nef}{\mathrm{Nef}}
\newcommand{\Td}{\mathrm{Td}}
\newcommand{\mult}{\mathrm{mult}}
\newcommand{\NE}{\overline{\mathrm{NE}}}
\newcommand{\pair}[2]{\langle #1,#2\rangle}

\begin{document}

\title{Uniqueness of toric structures on monotone symplectic manifolds}
\author{Yunhyung Cho}
\address{Department of Mathematics Education, Sungkyunkwan University, Seoul, Republic of Korea}
\email{yunhyung@skku.edu}
\subjclass[2020]{53D20, 53D35, 14M25, 14J45, 57S15}
\keywords{symplectic toric manifold, monotone symplectic manifold, toric Fano variety, cohomological rigidity}

\begin{abstract}
	We prove that any two $n$-dimensional tori in the Hamiltonian diffeomorphism group of a closed connected monotone symplectic $2n$-manifold are conjugate by a symplectomorphism acting trivially on integral cohomology, which completely answers a question of McDuff.
	The proof rests on the following cohomological criterion: a graded ring isomorphism between the integral cohomology rings of two smooth toric Fano varieties is induced by a toric isomorphism if and only if it preserves the Todd classes.
	For a monotone symplectic toric manifold, we also show that the symplectic mapping class group modulo the symplectic Torelli group is isomorphic to the component group of the automorphism group of the associated toric Fano variety.
	Moreover, the number of conjugacy classes of $n$-dimensional tori in the Hamiltonian diffeomorphism group is equal to the order of the symplectic Torelli group.
\end{abstract}

\maketitle

\section{Introduction}
\label{secIntroduction}

Let $(M,\omega)$ be a closed connected symplectic manifold of dimension $2n$.
We denote by $\Symp(M,\omega)$ and $\Ham(M,\omega)$ the groups of symplectomorphisms and Hamiltonian diffeomorphisms of $(M,\omega)$, respectively.
A {\em toric structure} on $(M,\omega)$ is an effective Hamiltonian action $\rho\colon T^n\to\Ham(M,\omega)$ of the torus $T^n=(S^1)^n$.
Two toric structures $\rho_0$ and $\rho_1$ are {\em equivalent} if there exist a symplectomorphism $\Psi$ of $(M,\omega)$ and an automorphism $\phi$ of $T^n$ such that
\begin{equation}\label{eq_equivalence}
\Psi(\rho_0(t)x)=\rho_1(\phi(t))\Psi(x)\qquad(t\in T^n,\ x\in M).
\end{equation}
Since the actions are effective, $\rho_0$ and $\rho_1$ are equivalent if and only if the $n$-dimensional tori $\rho_0(T^n)$ and $\rho_1(T^n)$ in $\Ham(M,\omega)$ are conjugate in $\Symp(M,\omega)$.
Thus toric structures on $(M,\omega)$ up to equivalence correspond to conjugacy classes of $n$-dimensional tori in $\Ham(M,\omega)$ under $\Symp(M,\omega)$ \cite[Remark~1.3(v)]{McDuff}.
Unlike maximal compact tori in a finite-dimensional Lie group, these tori may form several conjugacy classes in the infinite-dimensional group $\Symp(M,\omega)$.
For instance, if $\kappa\geq1$, then $S^2\times S^2$ with a product symplectic form for which the two factors have area ratio $\kappa$ carries exactly $\lceil\kappa\rceil$ inequivalent toric structures \cite[Theorem~2]{Karshon} (see also \cite[Example~2.6]{KKP}).
Small toric blow-ups produce many further examples \cite[Proposition~1.4]{McDuff}.
On the other hand, the number of equivalence classes of toric structures on $(M,\omega)$ is always finite.
This was proved by Karshon--Kessler--Pinsonnault \cite{KKP} in dimension four (see also \cite{Pin}) and by Borisov and McDuff \cite[Theorem~1.2]{McDuff} in all dimensions.

Recall that a symplectic form $\omega$ is called {\em monotone} if $[\omega]=\lambda\, c_1(TM)$ in $H^2(M;\R)$ for some $\lambda>0$.
In \cite{McDuff}, McDuff raised the following question.

\begin{question}[{\cite[Question~1.11]{McDuff}}]
	Is there a monotone toric manifold $(M,\omega)$ with more than one toric structure?
\end{question}

The following theorem gives a complete answer to this question.

\begin{thmx}\label{thm_McDuff}
	Any two toric structures on a closed connected monotone symplectic manifold $(M,\omega)$ are equivalent.
	Moreover, the symplectomorphism $\Psi$ in \eqref{eq_equivalence} can be chosen to act trivially on $H^*(M;\Z)$.
\end{thmx}

More generally, every closed connected symplectic manifold admits at most one toric structure up to equivalence for which the associated toric variety is Fano (Corollary~\ref{cor_fano}).
This generalizes Theorem~\ref{thm_McDuff} since the toric variety associated with any toric structure on a monotone symplectic manifold is Fano.

McDuff's question had been answered only for special classes of manifolds.
For instance, McDuff proved the uniqueness for monotone products of two projective spaces \cite[Proposition~1.8]{McDuff}.
Fanoe then extended it to monotone symplectic toric manifolds with $b_2(M)=2$ \cite[Theorem~1.1, Lemma~1.14 and Corollary~1.15]{Fanoe}.
Later, the uniqueness for monotone Bott manifolds was proved in \cite{CLMPB}.

Each toric structure on $(M,\omega)$ gives rise to a smooth projective toric variety.
The fan of a smooth complete toric variety is determined by the equivariant cohomology algebra over $H^*(BT;\Z)$ together with the equivariant first Chern class \cite{MasudaEq} (see \cite[Remark~2.5(3)]{HKM} for a correction).
However, these equivariant data depend on the choice of a torus action.
In McDuff's question, only the symplectic manifold $(M,\omega)$ is given and the fan has to be recovered without specifying a torus action.

For this purpose, it suffices to recover the classes $D_1,\ldots,D_r\in H^2(M;\Z)$ of the torus-invariant prime divisors.
Indeed, the integral linear relations and the vanishing square-free products among these classes determine the fan (see \cite[Theorems~4.1.3 and 12.4.4]{CLS} and Lemma~\ref{lemma_cone_detection}).
However, the ordinary cohomology ring alone does not tell which classes in $H^2(M;\Z)$ are the classes $D_1,\ldots,D_r$.
Borisov and McDuff showed that the cohomology ring together with the classes $[\omega]$, $c_1(TM)$ and $c_2(TM)$ leaves only finitely many possibilities for $D_1,\ldots,D_r$ \cite[\S3.1]{McDuff}.
We show that the cohomology ring and the total Chern class $c(TM)$ (or equivalently the Todd class $\Td(TM)$) determine the multiset $\{D_1,\ldots,D_r\}$ uniquely in the monotone case (see Theorems~\ref{thm_main} and \ref{thm_multiset}).

An algebraic approach to the monotone case was proposed in \cite{CLMPB}.
The {\em $c_1$-cohomological rigidity conjecture} \cite[Conjecture~1.4]{CLMPB} asserts that two smooth toric Fano varieties are isomorphic whenever there is a graded ring isomorphism between the integral cohomology rings preserving the first Chern classes.
By \cite[\S1]{CLMPB} and \cite[Proposition~1.4]{CLMP2}, the conjecture implies the uniqueness of toric structures on monotone symplectic manifolds up to conjugacy by symplectomorphisms.
The conjecture has been verified for Fano Bott manifolds \cite{CLMPB} and for smooth toric Fano varieties of Picard number two \cite{CLMP2}.
It also holds when $n\in\{3,4\}$ or $b_2\geq2n-2$ by \cite[Theorem~1.2]{HKM}.

The proof of Theorem~\ref{thm_McDuff} rests on a refined version of the $c_1$-cohomological rigidity conjecture.
Let $(M,\omega)$ be a monotone symplectic manifold with two toric structures.
The toric structures give two $\omega$-compatible integrable complex structures on $M$, and the resulting toric varieties are Fano since $c_1$ is a positive multiple of the K\"ahler class $[\omega]$.
Since the space of $\omega$-compatible almost complex structures is connected, the two varieties also have the same total Chern class.
Hence the identity map of $H^*(M;\Z)$ is a graded ring isomorphism between the cohomology rings of the two varieties preserving the total Chern classes.
Thus Theorem~\ref{thm_McDuff} is a consequence of the next theorem, in which the first Chern class is refined to the total Chern class and the Todd class.

\begin{thmx}\label{thm_main}
	Let $X$ and $Y$ be smooth toric Fano varieties and let $\Phi\colon H^*(X;\Z)\to H^*(Y;\Z)$ be a graded ring isomorphism.
	Then the following are equivalent.
	\begin{enumerate}
	\item $\Phi(c(TX))=c(TY)$.
	\item $\Phi_\Q(\Td(TX))=\Td(TY)$, where $\Phi_\Q=\Phi\otimes\Q$.
	\item There is a toric isomorphism $f\colon Y\to X$ with $f^*=\Phi$.
	\end{enumerate}
\end{thmx}

We now outline the proof of Theorem~\ref{thm_main}.
The main part is the implication (2)$\Rightarrow$(3).
Suppose that $\Phi$ preserves the Todd classes.
Then $\Phi$ also preserves $c_1$ and $c_2$.
For $Z=X,Y$, let $\Sym^2H^2(Z;\R)$ be the symmetric square of $H^2(Z;\R)$ with the product denoted by $\odot$.
The cup product induces a linear map
\[
\mu_Z\colon\Sym^2H^2(Z;\R)\longrightarrow H^4(Z;\R),\qquad \alpha\odot\beta\longmapsto\alpha\beta.
\]
Let $\Phi_2$ and $\Phi_4$ be the isomorphisms induced by $\Phi$ on $H^2(\,\cdot\,;\R)$ and $H^4(\,\cdot\,;\R)$, respectively.
Since $\Phi$ preserves the cup product, the diagram
\[
\begin{tikzcd}
\Sym^2H^2(X;\R) \arrow[r, "\Sym^2\Phi_2"] \arrow[d, "\mu_X"'] & \Sym^2H^2(Y;\R) \arrow[d, "\mu_Y"] \\
H^4(X;\R) \arrow[r, "\Phi_4"'] & H^4(Y;\R)
\end{tikzcd}
\]
commutes.
Let $D_i^X$ be the classes of the torus-invariant prime divisors of $X$.
We put $\MM_X=\sum_iD_i^X\odot D_i^X$ and define $\MM_Y$ similarly.
Then $\mu_X(\MM_X)=c_1(TX)^2-2c_2(TX)$ and $\mu_Y(\MM_Y)=c_1(TY)^2-2c_2(TY)$.
Since $\Phi$ preserves $c_1$ and $c_2$, it follows that $\Phi_4(\mu_X(\MM_X))=\mu_Y(\MM_Y)$.
Although $\mu_Y$ is not injective in general, we prove that $\Sym^2\Phi_2$ maps $\MM_X$ itself to $\MM_Y$ (Corollary~\ref{cor_tensor_invariance}):
\[
(\Sym^2\Phi_2)(\MM_X)=\MM_Y.
\]
We regard $\MM_X$ as a positive definite quadratic form on $H_2(X;\R)$ and denote the dual quadratic form on $H^2(X;\R)$ by $q_X$.
Then $q_Y(\Phi_2(\alpha))=q_X(\alpha)$ for every $\alpha\in H^2(X;\R)$.
Moreover, we have $q_X(D_i^X)<1$ and $q_Y(D_j^Y)<1$ for all $i$ and $j$ (Lemma~\ref{lemma_short_divisors}).
Using Musta\c{t}\u{a}'s vanishing theorem \cite{Mustata}, we show that the line bundles $\OO_X(\alpha)$ and $\OO_Y(\Phi(\alpha))$ have no higher cohomology for every $\alpha\in H^2(X;\Z)$ with $q_X(\alpha)\leq1$.
Since $\Phi$ preserves the Todd classes, the Hirzebruch--Riemann--Roch theorem gives
\[
h^0(X,\OO_X(\alpha))=h^0(Y,\OO_Y(\Phi(\alpha)))\qquad(q_X(\alpha)\leq1).
\]
By Cox's description of the total coordinate ring \cite{Cox}, these dimensions are the numbers of monomials of degrees $\alpha$ and $\Phi(\alpha)$ in the Cox rings of $X$ and $Y$.
Here the degrees of the variables are the classes $D_i^X$ and $D_j^Y$, respectively.
For $\alpha\neq0$, the number of variables of degree $\alpha$ is the number of all monomials of degree $\alpha$ minus the number of monomials of degree $\alpha$ with at least two factors.
The latter number is determined by the variables of smaller degree with respect to the ample class $c_1(TX)$.
Hence an induction on the degree shows that $\Phi$ maps the multiset $\{D_i^X\}$ onto $\{D_j^Y\}$.
Together with the cup product, this multiset determines the fan.
Therefore $\Phi$ is induced by a toric isomorphism.

The Fano assumption in Theorem~\ref{thm_main} cannot be weakened to the weak Fano condition.
For example, the weak Fano surface $\F_2$ and $\p^1\times\p^1$ are not isomorphic although there is a graded ring isomorphism $H^*(\F_2;\Z)\to H^*(\p^1\times\p^1;\Z)$ preserving the total Chern classes.
Moreover, the integral coefficients cannot be replaced by the rational coefficients.
For instance, the Fano surfaces $\F_1$ and $\p^1\times\p^1$ are not isomorphic although there is a graded ring isomorphism $H^*(\F_1;\Q)\to H^*(\p^1\times\p^1;\Q)$ preserving the total Chern classes.
Here $\F_a$ denotes the Hirzebruch surface containing a curve $S$ with $S\cdot S=-a$.
Both isomorphisms send the classes $F$ and $S+\frac a2F$ to the classes of $\{pt\}\times\p^1$ and $\p^1\times\{pt\}$, where $F$ is a fiber of $\F_a$.

It is natural to ask whether toric structures are also unique up to conjugacy by Hamiltonian diffeomorphisms.
Let $(M,\omega)$ be a closed connected monotone symplectic manifold with a toric structure.
Then $M$ is simply connected \cite[\S12.1]{CLS}, and hence $\Ham(M,\omega)$ is the identity component of $\Symp(M,\omega)$ \cite{MSa}.
Every symplectomorphism of $(M,\omega)$ acts on $H^*(M;\Z)$ by a graded ring automorphism preserving the total Chern class $c(TM)$.
Since isotopic symplectomorphisms induce the same automorphism, this action factors through the symplectic mapping class group $\pi_0\Symp(M,\omega)$.
The kernel of the induced action is the symplectic Torelli group $\pi_0\Symp_h(M,\omega)$, where $\Symp_h(M,\omega)$ denotes the group of symplectomorphisms acting trivially on $H^*(M;\Z)$.
On the other hand, Theorem~\ref{thm_main} asserts that $\Phi$ itself is induced by a toric isomorphism.
In particular, the case $Y=X$ shows that every graded ring automorphism of $H^*(X;\Z)$ preserving the total Chern class $c(TX)$ is induced by a toric automorphism of $X$.
This leads to the following description of the quotient $\pi_0\Symp(M,\omega)/\pi_0\Symp_h(M,\omega)$.

\begin{corx}\label{cor_mcg}
	Let $(M,\omega)$ be a closed connected monotone symplectic toric manifold, and let $X$ be the smooth toric Fano variety associated with a toric structure on $(M,\omega)$.
	Then $\pi_0\Symp(M,\omega)/\pi_0\Symp_h(M,\omega)$ is isomorphic to the component group $\Aut(X)/\Aut^0(X)$ of the automorphism group of $X$.
	Under the actions on $H^*(M;\Z)$, both groups are identified with the group of graded ring automorphisms of $H^*(M;\Z)$ preserving the total Chern class $c(TM)$.
\end{corx}

The group $\Aut(X)/\Aut^0(X)$ can be computed from the fan $\Sigma$ of $X$ by results of Demazure \cite{Demazure} and Cox \cite[Corollary~4.7]{Cox}.
Namely, $\Aut(X)/\Aut^0(X)$ is the quotient of the group of lattice automorphisms preserving $\Sigma$ by the product of the symmetric groups on the sets of rays with the same divisor class.
By Proposition~\ref{prop_split}, the quotient map $\pi_0\Symp(M,\omega)\to\pi_0\Symp(M,\omega)/\pi_0\Symp_h(M,\omega)$ splits, i.e., there is an isomorphism
\[
\pi_0\Symp(M,\omega)\cong\pi_0\Symp_h(M,\omega)\rtimes\bigl(\Aut(X)/\Aut^0(X)\bigr).
\]

By Corollary~\ref{cor_ham}, the symplectic Torelli group acts freely and transitively on the set of conjugacy classes of $n$-dimensional tori in the group $\Ham(M,\omega)$.
In particular, the number of these conjugacy classes is equal to the order of the symplectic Torelli group.
Thus toric structures on $(M,\omega)$ are unique up to conjugacy in $\Ham(M,\omega)$ if and only if the symplectic Torelli group is trivial.
In dimension four, Pinsonnault \cite[Theorem~1.3]{Pin} showed that the number of conjugacy classes of $2$-dimensional tori in the group $\Ham(M,\omega)$ is finite if and only if $\pi_0\Symp(M,\omega)$ is finite.
Corollaries~\ref{cor_mcg} and \ref{cor_ham} show that the analogous statement holds in every dimension for monotone symplectic toric manifolds.

The symplectic Torelli groups of symplectic toric surfaces are trivial \cite[Corollary~4.6]{LLW}.
Hence toric structures on monotone symplectic $4$-manifolds are unique up to conjugacy in $\Ham(M,\omega)$.
In this case, Corollary~\ref{cor_mcg} also recovers the known computations of $\pi_0\Symp(M,\omega)$ (see \cite{Evans, LLWa} and the references therein).
In higher dimensions, we ask the following question.

\begin{question}
	Let $(M,\omega)$ be a closed connected monotone symplectic toric manifold.
	Does every symplectomorphism of $(M,\omega)$ acting trivially on $H^*(M;\Z)$ lie in $\Ham(M,\omega)$?
\end{question}

By Corollaries~\ref{cor_mcg} and \ref{cor_ham}, a positive answer to the above question would give the uniqueness of toric structures up to conjugacy in $\Ham(M,\omega)$ and an isomorphism $\pi_0\Symp(M,\omega)\cong\Aut(X)/\Aut^0(X)$.

This paper is organized as follows.
In Section~\ref{secPreliminaries}, we recall basic facts on smooth toric varieties and toric Mori theory.
Sections~\ref{secTheQuadraticForm}--\ref{secRecoveringTheDivisorClassesAndTheFan} are devoted to the proof of Theorem~\ref{thm_main}.
In Section~\ref{secTheQuadraticForm}, we prove that the isomorphism between the symmetric squares induced by $\Phi$ maps $\MM_X$ to $\MM_Y$.
In Section~\ref{secVanishingOfHigherCohomology}, we prove the vanishing of the higher cohomology of $\OO_X(\alpha)$ for every $\alpha$ with $q_X(\alpha)\leq1$.
In Section~\ref{secRecoveringTheDivisorClassesAndTheFan}, we recover the classes of the torus-invariant prime divisors together with the fan and complete the proof of Theorem~\ref{thm_main}.
In Section~\ref{secProofsOfTheoremAAndCorollaryC}, we prove Theorem~\ref{thm_McDuff} and the generalization in Corollary~\ref{cor_fano}.
In Section~\ref{secMappingClassGroup}, we prove Corollary~\ref{cor_mcg} and show that toric structures on $(M,\omega)$ are unique up to conjugacy in $\Ham(M,\omega)$ if and only if the symplectic Torelli group is trivial.

\section{Smooth toric varieties}
\label{secPreliminaries}

Throughout this paper, all varieties are defined over $\C$.
Let $\mathbb{T}\cong(\C^*)^n$ be an algebraic torus.
We denote by $N\cong\Z^n$ the lattice of one-parameter subgroups of $\mathbb{T}$ and by $M=\operatorname{Hom}(N,\Z)$ the lattice of characters of $\mathbb{T}$.
The pairing of $m\in M$ and $u\in N$ is denoted by $\pair{m}{u}$.
For a fan $\Sigma$ in $N_\R=N\otimes\R$, we denote by $X=X_\Sigma$ the associated toric variety with the dense torus $\mathbb{T}$.
A smooth toric Fano variety means a smooth projective toric variety with ample anticanonical divisor.
A {\em toric isomorphism} between smooth toric varieties is an isomorphism of varieties induced by a lattice isomorphism carrying one fan onto the other \cite[Theorem~3.3.4]{CLS}.

Let $X=X_\Sigma$ be a smooth projective toric variety.
We write $\Sigma(1)$ for the set of rays of $\Sigma$ and $u_1,\ldots,u_r\in N$ for the minimal generators of the rays in $\Sigma(1)$.
The corresponding torus-invariant prime divisors are denoted by $D_1,\ldots,D_r$.
We say that a subset $I\subset\{1,\ldots,r\}$ spans a cone if $\{u_i\}_{i\in I}$ spans a cone of $\Sigma$.
We use the following notation.
{\renewcommand{\arraystretch}{1.15}
\begin{longtable}{l|p{0.68\textwidth}}
$c_k(X)$ & the Chern class $c_k(TX)$, where $c_1(X)=[-K_X]$\\
$\Pic(X)$ & the Picard group $\Pic(X)=H^2(X;\Z)$\\
$D_i$ or $D_i^X$ & the class of $D_i$ in $\Pic(X)$ ($D_i^X$ when we need to specify $X$)\\
$N^1(X)$ & $\Pic(X)\otimes\R=H^2(X;\R)$\ (real divisor classes)\\
$N_1(X)_\Z$ & $\operatorname{Hom}(\Pic(X),\Z)=H_2(X;\Z)$\ (integral curve classes)\\
$N_1(X)$ & $\operatorname{Hom}(N^1(X),\R)=H_2(X;\R)$\ (real curve classes)\\
$\alpha\cdot C$ & the pairing of $\alpha\in N^1(X)$ and $C\in N_1(X)$\\
$\OO_X(\alpha)$ & the line bundle of class $\alpha\in\Pic(X)$\\
$\Amp(X)$ & the open cone of ample classes in $N^1(X)$\\
$\Nef(X)$ & the cone of nef classes in $N^1(X)$\\
$\NE(X)$ & the Mori cone in $N_1(X)$
\end{longtable}}
\noindent Here $\Pic(X)=H^2(X;\Z)$ by the exponential sequence, since $H^j(X,\OO_X)=0$ for $j>0$ \cite[\S9.2]{CLS}.
By \cite[Theorems~6.3.20 and 6.3.22]{CLS}, $\NE(X)$ is a strongly convex rational polyhedral cone generated by the classes of torus-invariant curves.
In particular, $\NE(X)$ is generated by the primitive integral generators of the extremal rays.
We also have
\begin{equation}\label{eq_cone_duality}
\overline{\Amp(X)}=\Nef(X),\qquad \Nef(X)^\vee=\NE(X).
\end{equation}
Hence an ample class is positive on $\NE(X)\setminus\{0\}$.

Recall from \cite[Theorem~4.1.3]{CLS} that there is an exact sequence
\begin{equation}\label{eq_divisor_sequence}
0\longrightarrow M\xrightarrow{\ \iota\ }\Z^r\xrightarrow{\ p\ }\Pic(X)\longrightarrow0,\qquad \iota(m)=(\pair{m}{u_i})_i,\quad p({\bf e}_i)=D_i.
\end{equation}
Dualizing \eqref{eq_divisor_sequence}, we obtain the exact sequence
\[
0\longrightarrow N_1(X)_\Z\longrightarrow\Z^r\longrightarrow N\longrightarrow0,\qquad {\bf e}_i\longmapsto u_i.
\]
Hence for every $C\in N_1(X)$ the numbers $a_i=D_i\cdot C$ satisfy
\begin{equation}\label{eq_curve_coordinates}
\sum_i a_iu_i=0,\qquad c_1(X)\cdot C=\sum_ia_i,
\end{equation}
where $c_1(X)=\sum_iD_i$ by \eqref{eq_toric_chern} below.
Conversely, every integral relation $\sum_ia_iu_i=0$ comes from a unique $C\in N_1(X)_\Z$ in this way \cite[Proposition~1.3]{Cas}.

By the Danilov--Jurkiewicz theorem \cite[Theorem~12.4.4]{CLS},
\begin{equation}\label{eq_cohomology}
H^*(X;\Z)=\Z[x_1,\ldots,x_r]/(I_{\mathrm{SR}}+J),\qquad x_i\longmapsto D_i,
\end{equation}
where $J$ is generated by $\sum_i\pair{m}{u_i}x_i$ for $m\in M$, and $I_{\mathrm{SR}}$ is generated by the monomials $\prod_{i\in I}x_i$ such that $I$ does not span a cone.
In particular, $H^*(X;\Z)$ is torsion-free and generated by $H^2(X;\Z)$.

We denote by $\Td(E)$ the Todd class of a complex vector bundle $E$, which is the multiplicative characteristic class associated with the power series $x/(1-e^{-x})$.
In terms of the Chern classes $c_k=c_k(E)$, we have
\begin{equation}\label{eq_Todd_definition}
\Td(E)=1+\frac{c_1}{2}+\frac{c_1^2+c_2}{12}+\frac{c_1c_2}{24}+(\text{terms of degree}\geq8).
\end{equation}
By the toric Euler sequence \cite[Theorem~8.1.6]{CLS},
\begin{equation}\label{eq_toric_chern}
c(TX)=\prod_{i=1}^r(1+D_i),\qquad \Td(TX)=\prod_{i=1}^r\frac{D_i}{1-e^{-D_i}}.
\end{equation}

\begin{lemma}\label{lemma_cone_detection}
	Let $I\subset\{1,\ldots,r\}$.
	Then $\prod_{i\in I}D_i\neq0$ in $H^*(X;\Z)$ if and only if $I$ spans a cone.
\end{lemma}

\begin{proof}
If $I$ does not span a cone, then the product vanishes by \eqref{eq_cohomology}.
If $I$ spans a cone, then $I$ is contained in a subset $I'$ spanning an $n$-dimensional cone since $\Sigma$ is complete.
Since $X$ is smooth, the divisors $D_i$ with $i\in I'$ meet transversally at a single point.
Hence $\prod_{i\in I'}D_i$ is the class of a point, and in particular $\prod_{i\in I}D_i\neq0$.
\end{proof}

A {\em primitive collection} is a subset $P\subset\{1,\ldots,r\}$ which does not span a cone, while every proper subset of $P$ spans a cone \cite{Batyrev}.
Since $\Sigma$ is complete, $\sum_{i\in P}u_i$ lies in the relative interior of a unique cone $\sigma_P$.
We thus obtain the {\em primitive relation}
\begin{equation}\label{eq_primitive_relation}
\sum_{i\in P}u_i=\sum_{j\in S_P}b_ju_j,\qquad b_j\in\Z_{>0},
\end{equation}
where $\{u_j\}_{j\in S_P}$ is the set of ray generators of $\sigma_P$.
The coefficients are integers since $\Sigma$ is smooth.
Moreover, $P\cap S_P=\varnothing$.
Indeed, suppose that $P\cap S_P\neq\varnothing$.
Then $P\setminus S_P\neq\varnothing$, since otherwise $P$ would span a face of $\sigma_P$.
Cancelling the common terms in \eqref{eq_primitive_relation}, we see that the vector $\sum_{i\in P\setminus S_P}u_i$ lies both in $\sigma_P$ and in the cone $\sigma'$ of $\Sigma$ spanned by $P\setminus S_P$.
This vector is nonzero since the $u_i$ with $i\in P\setminus S_P$ are linearly independent.
However, $\sigma_P\cap\sigma'$ is a common face of $\sigma_P$ and $\sigma'$.
This face is the origin since $\sigma_P$ and $\sigma'$ have no common ray.
This is a contradiction.

By \eqref{eq_curve_coordinates}, the relation \eqref{eq_primitive_relation} defines a class $C_P\in N_1(X)_\Z$ such that $D_l\cdot C_P$ is equal to $1$ for $l\in P$ and to $-b_l$ for $l\in S_P$ and vanishes otherwise.
Note that $c_1(X)\cdot C_P=|P|-\sum_{j\in S_P}b_j$.
Moreover, $D_l\cdot C_P\leq1$ for every $l$ with equality if and only if $l\in P$.

We use the following facts from toric Mori theory.

\begin{theorem}[{\cite[Lemma~1.4 and Theorem~1.5]{Cas}, \cite[Theorem~2.4]{Reid}}]\label{thm_mori}
	Let $X$ be a smooth projective toric variety.
	\begin{enumerate}
	\item For every primitive collection $P$, we have $C_P\in\NE(X)$.
	\item Let $C$ be the primitive integral generator of an extremal ray of $\NE(X)$.
	Then $C=C_P$ for some primitive collection $P$.
	Moreover, $(P\setminus\{k\})\cup S_P$ spans a cone for every $k\in P$.
	\end{enumerate}
\end{theorem}

\begin{lemma}\label{lemma_subtract_one}
	If $X$ is a smooth toric Fano variety, then $c_1(X)-D_i$ is nef for every $i$.
\end{lemma}

\begin{proof}
Let $C$ be the primitive generator of an extremal ray of $\NE(X)$.
Then $c_1(X)\cdot C\geq1$ since $c_1(X)$ is ample and $C$ is integral.
By Theorem~\ref{thm_mori}(2), we have $C=C_P$ for some primitive collection $P$ and hence $D_i\cdot C\leq1$.
Thus $c_1(X)-D_i$ is nonnegative on the generators of $\NE(X)$, and hence $c_1(X)-D_i$ is nef by \eqref{eq_cone_duality}.
\end{proof}

\begin{lemma}\label{lemma_primitive_pairs}
	Let $X$ be a smooth toric Fano variety and let $P=\{i,j\}$ be a primitive collection.
	Then either $u_i+u_j=0$, or $u_i+u_j=u_k$ for some $k$.
	In the second case, $C_P$ generates an extremal ray of $\NE(X)$ and both $\{i,k\}$ and $\{j,k\}$ span cones.
\end{lemma}

\begin{proof}
By Theorem~\ref{thm_mori}(1), $C_P$ is a nonzero element of $\NE(X)$.
Since $c_1(X)$ is ample, we have $0<c_1(X)\cdot C_P=2-\sum_{l\in S_P}b_l$.
Since the $b_l$ are positive integers, either $S_P=\varnothing$ or $S_P=\{k\}$ with $b_k=1$.
This proves the first assertion.

The following argument is the one in the proof of \cite[Proposition~4.3]{Cas}.
Suppose that $u_i+u_j=u_k$, and put $L=c_1(X)-\frac12(D_i+D_j)$.
Then $L\cdot C_P=1-1=0$.
Let $C$ be the primitive generator of an extremal ray of $\NE(X)$ with $C\neq C_P$, and write $C=C_Q$ as in Theorem~\ref{thm_mori}(2).
If $Q$ contained both $i$ and $j$, then we would have $P=Q$ since $P$ does not span a cone and every proper subset of $Q$ spans a cone.
This contradicts $C\neq C_P$.
Thus $Q$ contains at most one of $i$ and $j$.
Since $D_l\cdot C_Q=1$ for $l\in Q$ and $D_l\cdot C_Q\leq0$ for $l\notin Q$, we obtain $(D_i+D_j)\cdot C\leq1$.
Hence $L\cdot C\geq1-\frac12>0$.
If $C_P$ were not extremal, then $C_P$ would be a nonnegative combination of such $C$.
This would give $L\cdot C_P>0$, which is a contradiction.
Therefore $C_P$ spans an extremal ray, and $C_P$ is primitive since $D_i\cdot C_P=1$.
The last assertion follows from Theorem~\ref{thm_mori}(2) applied to $C=C_P$.
\end{proof}

\section{Invariance of the quadratic form \texorpdfstring{$\MM_X$}{M\_X}}
\label{secTheQuadraticForm}

Let $X$ and $Y$ be smooth toric Fano varieties of dimension $n\geq1$ and let $\Phi\colon H^*(X;\Z)\to H^*(Y;\Z)$ be a graded ring isomorphism.
We also denote by $\Phi$ the induced maps on rational and real cohomology.
Let $\Phi^\vee\colon N_1(Y)\to N_1(X)$ be the dual map defined by
\[
\alpha\cdot\Phi^\vee(C)=\Phi(\alpha)\cdot C\qquad(\alpha\in N^1(X),\ C\in N_1(Y)).
\]
Note that $\Phi^\vee$ restricts to an isomorphism $N_1(Y)_\Z\to N_1(X)_\Z$.
In this section and the next, we use only the condition that $\Phi$ preserves $c_1$ and $c_2$.
The hypothesis in Theorem~\ref{thm_main}(2) is
\begin{equation}\label{eq_Phi_hypothesis}
\Phi(\Td(TX))=\Td(TY),
\end{equation}
and it is used from Section~\ref{secRecoveringTheDivisorClassesAndTheFan} on.

\begin{lemma}\label{lemma_todd_low_degree}
	Condition~\eqref{eq_Phi_hypothesis} implies that $\Phi$ preserves $c_1$ and $c_2$.
\end{lemma}

\begin{proof}
Let $\Td_k$ denote the component of the Todd class of degree $2k$.
Then $c_1=2\Td_1$ and $c_2=12\Td_2-c_1^2$ by \eqref{eq_Todd_definition}.
Thus $\Phi$ preserves $c_1$ and $c_2$ in rational cohomology, and hence in integral cohomology since $H^*(Y;\Z)$ is torsion-free.
\end{proof}

\begin{lemma}\label{lemma_positive_degree}
	Suppose that $\Phi$ preserves $c_1$.
	Then
	\[
	\int_Y\Phi(\xi)=\int_X\xi\qquad(\xi\in H^{2n}(X;\Z)).
	\]
	Moreover, let $\eta_X\in N_1(X)_\Z$ and $\eta_Y\in N_1(Y)_\Z$ be the curve classes defined by
	\[
	\alpha\cdot\eta_X=\int_X\alpha\,c_1(X)^{n-1}\quad(\alpha\in N^1(X)),\qquad \beta\cdot\eta_Y=\int_Y\beta\,c_1(Y)^{n-1}\quad(\beta\in N^1(Y)).
	\]
	Then $\Phi^\vee(\eta_Y)=\eta_X$, and we have $D_i^X\cdot \eta_X>0$ and $D_j^Y\cdot \eta_Y>0$ for all $i$ and $j$.
\end{lemma}

\begin{proof}
On $H^{2n}(\,\cdot\,;\Z)\cong\Z$, the map $\Phi$ is multiplication by $\varepsilon=\pm1$.
Since $\Phi(c_1(X))=c_1(Y)$ and both classes are ample, we have $0<\int_Yc_1(Y)^n=\varepsilon\int_Xc_1(X)^n$.
Hence $\varepsilon=1$.
The identity $\Phi^\vee(\eta_Y)=\eta_X$ follows from $\Phi(c_1(X)^{n-1})=c_1(Y)^{n-1}$.
Finally, $D_i^X\cdot \eta_X>0$ since $D_i^X\cdot \eta_X$ is the degree of $D_i^X$ with respect to the ample class $c_1(X)$, and the same argument applies to $Y$.
\end{proof}

Let $\Sym N^1(X)$ be the symmetric algebra of $N^1(X)$.
We write $\alpha\odot\alpha'\in\Sym^2N^1(X)$ for the product in $\Sym N^1(X)$ and $\alpha\alpha'$ for the cup product.
An element of $\Sym^2N^1(X)$ is regarded as a quadratic form on $N_1(X)$ by $(\alpha\odot\alpha')(C)=(\alpha\cdot C)(\alpha'\cdot C)$.
We define
\[
\MM_X=\sum_{i=1}^r D_i\odot D_i\in\Sym^2N^1(X),\qquad \mu_X\colon\Sym^2N^1(X)\longrightarrow H^4(X;\R),\quad \alpha\odot\alpha'\longmapsto\alpha\alpha'.
\]
Then $\MM_X(C)=\sum_i(D_i\cdot C)^2$ for $C\in N_1(X)$, and $\MM_X$ is positive definite since the $D_i$ span $N^1(X)$.
By \eqref{eq_toric_chern}, $c_1$ and $c_2$ are the first two elementary symmetric polynomials in the $D_i$.
Hence
\begin{equation}\label{eq_tensor_cup}
\mu_X(\MM_X)=c_1(X)^2-2c_2(X).
\end{equation}

We now lift $\Phi$ to the symmetric square.
Let $\Phi_2\colon N^1(X)\to N^1(Y)$ and $\Phi_4\colon H^4(X;\R)\to H^4(Y;\R)$ be the isomorphisms induced by $\Phi$.
The map $\Phi_2$ extends uniquely to an algebra isomorphism $\Sym N^1(X)\to\Sym N^1(Y)$.
We denote by $\Sym^2\Phi_2\colon\Sym^2N^1(X)\to\Sym^2N^1(Y)$ the degree-two part of this isomorphism, which is given by
\[
(\Sym^2\Phi_2)(\alpha\odot\alpha')=\Phi_2(\alpha)\odot\Phi_2(\alpha')\qquad(\alpha,\alpha'\in N^1(X)).
\]
Since $\Phi$ is a ring homomorphism, the diagram
\begin{equation}\label{eq_lift_diagram}
\begin{tikzcd}
\Sym^2N^1(X) \arrow[r, "\Sym^2\Phi_2"] \arrow[d, "\mu_X"'] & \Sym^2N^1(Y) \arrow[d, "\mu_Y"] \\
H^4(X;\R) \arrow[r, "\Phi_4"'] & H^4(Y;\R)
\end{tikzcd}
\end{equation}
commutes.
Moreover, we have
\[
((\Sym^2\Phi_2)\Theta)(C)=\Theta(\Phi^\vee(C))\qquad(\Theta\in\Sym^2N^1(X),\ C\in N_1(Y)).
\]
Indeed, both sides are equal to $(\Phi_2(\alpha)\cdot C)(\Phi_2(\alpha')\cdot C)$ for $\Theta=\alpha\odot\alpha'$ by the definition of $\Phi^\vee$, and the elements $\alpha\odot\alpha'$ span $\Sym^2N^1(X)$.

If $\Phi$ preserves $c_1$ and $c_2$, then \eqref{eq_tensor_cup} gives $\Phi_4(\mu_X(\MM_X))=\mu_Y(\MM_Y)$.
Hence $(\Sym^2\Phi_2)(\MM_X)-\MM_Y$ lies in $\ker\mu_Y$.
The main results of this section are Proposition~\ref{prop_tensor_invariance} and Corollary~\ref{cor_tensor_invariance}, which show that this difference vanishes.
In other words, the lift $\Sym^2\Phi_2$ preserves not only the cohomology class $\mu_X(\MM_X)$ but also the formal sum $\MM_X$.
To this end, we first describe $\ker\mu_X$.

\begin{lemma}\label{lemma_quadratic_kernel}
	Let $X$ be a smooth toric Fano variety.
	For each primitive collection $P=\{i,j\}$ of cardinality two, put $\Delta_P=D_i\odot D_j$.
	Then the elements $\Delta_P$ form a basis of $\ker\mu_X$.
	Moreover, every primitive collection $Q$ of cardinality two satisfies $\Delta_P(C_Q)=1$ if $P=Q$ and $\Delta_P(C_Q)=0$ if $P\neq Q$.
\end{lemma}

\begin{proof}
Let $R=\R[x_1,\ldots,x_r]$, and let $I_\R=I_{\mathrm{SR}}\otimes\R$ and $J_\R=J\otimes\R$ be the ideals in \eqref{eq_cohomology}.
Since $J_\R$ is generated by the linear forms in $\iota(M_\R)$ and $\R^r/\iota(M_\R)=N^1(X)$ by \eqref{eq_divisor_sequence}, we have $R/J_\R=\Sym N^1(X)$.
Hence $\ker\mu_X=((I_\R)_2+(J_\R)_2)/(J_\R)_2$, where the subscript denotes the part of polynomial degree two.
Since every ray spans a cone, $(I_\R)_2$ is spanned by the monomials $x_ix_j$ with $\{i,j\}$ a primitive collection.
Thus $\ker\mu_X$ is spanned by the $\Delta_P$.

Let $P=\{i,j\}$ and $Q=\{k,l\}$ be primitive collections.
Then $\Delta_P(C_Q)=(D_i\cdot C_Q)(D_j\cdot C_Q)$, and in particular $\Delta_Q(C_Q)=1$.
Suppose that $\Delta_P(C_Q)\neq0$.
Then both $D_i\cdot C_Q$ and $D_j\cdot C_Q$ are nonzero.
If $u_k+u_l=0$, then $D_t\cdot C_Q\neq0$ only for $t\in\{k,l\}$, and hence $P=Q$.
If $u_k+u_l=u_s$, then $D_t\cdot C_Q\neq0$ only for $t\in\{k,l,s\}$, and hence $P$ is one of $\{k,l\}$, $\{k,s\}$ and $\{l,s\}$.
Since $\{k,s\}$ and $\{l,s\}$ span cones by Lemma~\ref{lemma_primitive_pairs}, we again obtain $P=Q$.
This proves the second assertion, which implies that the $\Delta_P$ are linearly independent.
\end{proof}

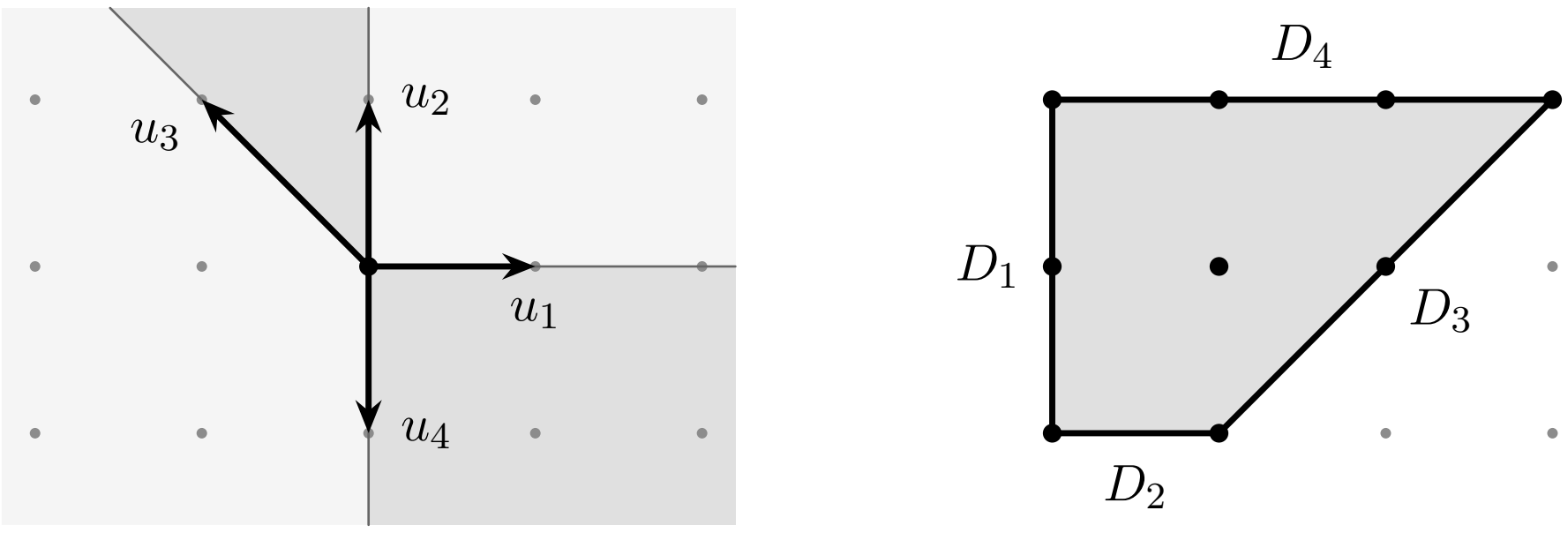
\begin{figure}[ht]
\centering
\begin{tikzpicture}[scale=1.25,line cap=round,line join=round]
	% two-dimensional cones
	\fill[black!4]  (0,0) -- (2.2,0) -- (2.2,1.55) -- (0,1.55) -- cycle;
	\fill[black!12] (0,0) -- (0,1.55) -- (-1.55,1.55) -- cycle;
	\fill[black!4]  (0,0) -- (-1.55,1.55) -- (-2.2,1.55) -- (-2.2,-1.55) -- (0,-1.55) -- cycle;
	\fill[black!12] (0,0) -- (0,-1.55) -- (2.2,-1.55) -- (2.2,0) -- cycle;
	% lattice points
	\foreach \x in {-2,...,2} \foreach \y in {-1,0,1} \fill[black!45] (\x,\y) circle (0.9pt);
	% rays
	\foreach \a in {(2.2,0),(0,1.55),(-1.55,1.55),(0,-1.55)} \draw[black!60,line width=0.5pt] (0,0) -- \a;
	% primitive generators
	\foreach \a in {(1,0),(0,1),(-1,1),(0,-1)} \draw[line width=1.3pt,-{Stealth[length=7pt,width=5.5pt]}] (0,0) -- \a;
	\fill (0,0) circle (1.6pt);
	\node[below=3pt] at (1,0) {$u_1$};
	\node[right=3pt] at (0,1) {$u_2$};
	\node[below left=0.5pt] at (-1,1) {$u_3$};
	\node[right=3pt] at (0,-1) {$u_4$};
	% reflexive polytope with vertices (-1,-1), (0,-1), (2,1), (-1,1)
	\begin{scope}[xshift=5.1cm]
		\filldraw[fill=black!12,line width=1.3pt] (-1,-1) -- (0,-1) -- (2,1) -- (-1,1) -- cycle;
		\foreach \a in {(1,-1),(2,-1),(2,0)} \fill[black!45] \a circle (0.9pt);
		\foreach \a in {(-1,-1),(0,-1),(1,0),(2,1),(1,1),(0,1),(-1,1),(-1,0),(0,0)} \fill \a circle (1.6pt);
		\node[left=3pt] at (-1,0) {$D_1$};
		\node[below=3pt] at (-0.5,-1) {$D_2$};
		\node[below right=1pt] at (1,0) {$D_3$};
		\node[above=3pt] at (0.5,1) {$D_4$};
	\end{scope}
\end{tikzpicture}
\caption{The fan of $\F_1$ (left) and the corresponding reflexive polytope (right).
The facet labelled by $D_i$ has the inward normal vector $u_i$.}
\label{fig_F1}
\end{figure}

\begin{example}\label{example_F1_kernel}
	Let $X$ be the Hirzebruch surface $\F_1$ with rays generated by $(u_1,u_2,u_3,u_4)=((1,0),(0,1),(-1,1),(0,-1))$ (see Figure~\ref{fig_F1}).
	Let $S=D_2$ be the $(-1)$-curve and $F=D_1$ a fiber.
	Then $(D_1,D_2,D_3,D_4)=(F,S,F,S+F)$ and $c_1(X)=2S+3F$.
	The primitive collections of cardinality two are $\{1,3\}$ and $\{2,4\}$, with relations $u_1+u_3=u_2$ and $u_2+u_4=0$.
	The corresponding curve classes are $C_{\{1,3\}}=[S]$ and $C_{\{2,4\}}=[F]$, of anticanonical degrees one and two.
	Thus $\ker\mu_X$ has the basis $F\odot F$ and $S\odot(S+F)$, and
	\[
	\MM_X=S\odot S+2F\odot F+(S+F)\odot(S+F).
	\]
	Here the divisor classes $S$, $F$ and $S+F$ are evaluated on the curve classes $[S]$ and $[F]$ by the intersection numbers
	\[
	F\cdot[S]=1,\quad S\cdot[S]=-1,\quad (S+F)\cdot[S]=0,\qquad F\cdot[F]=0,\quad S\cdot[F]=(S+F)\cdot[F]=1.
	\]
	Hence $\MM_X([S])=(-1)^2+2\cdot1^2+0^2=3$ and $\MM_X([F])=1^2+2\cdot0^2+1^2=2$.
\end{example}

\begin{proposition}\label{prop_tensor_invariance}
	Let $\mcal S_X$ be the set of $\Theta\in\Sym^2N^1(X)$ with $\mu_X(\Theta)=c_1(X)^2-2c_2(X)$ such that for every $C\in N_1(X)_\Z$
	\begin{equation}\label{eq_lower_bounds}
	\Theta(C)\geq3\quad\text{if }c_1(X)\cdot C=1,\qquad
	\Theta(C)\geq2\quad\text{if }c_1(X)\cdot C=2.
	\end{equation}
	Then $\MM_X$ is the unique element of $\mcal S_X$ which minimizes $\Theta(\eta_X)$.
\end{proposition}

\begin{proof}
We first show that $\MM_X\in\mcal S_X$.
The condition on $\mu_X(\MM_X)$ is \eqref{eq_tensor_cup}.
Let $C\in N_1(X)_\Z$ and put $a_i=D_i\cdot C\in\Z$.
Then $\sum_ia_i=c_1(X)\cdot C$ and $\sum_ia_iu_i=0$ by \eqref{eq_curve_coordinates}.
If $c_1(X)\cdot C=2$, then $\MM_X(C)=\sum_ia_i^2\geq\sum_ia_i=2$ since $a_i^2\geq a_i$ for integers.
If $c_1(X)\cdot C=1$, then $\MM_X(C)$ is odd since $a_i^2\equiv a_i\pmod 2$.
Moreover, $\MM_X(C)\neq1$.
Indeed, if $\MM_X(C)=1$, then exactly one $a_i$ is nonzero.
This is impossible since \eqref{eq_curve_coordinates} would give $u_i=0$ for this $i$.
Hence $\MM_X(C)\geq3$, and $\MM_X$ satisfies \eqref{eq_lower_bounds}.

Next, let $\Theta\in\mcal S_X$.
Since $\Theta-\MM_X\in\ker\mu_X$, Lemma~\ref{lemma_quadratic_kernel} gives
\[
\Theta-\MM_X=\sum_{P}\nu_P\,\Delta_P,\qquad \nu_P=\Theta(C_P)-\MM_X(C_P),
\]
where $P$ runs over the primitive collections of cardinality two.
By Lemma~\ref{lemma_primitive_pairs}, the nonzero intersection numbers $D_l\cdot C_P$ are $(1,1)$ or $(1,1,-1)$.
Accordingly, we have $c_1(X)\cdot C_P=2$ and $\MM_X(C_P)=2$ in the first case and $c_1(X)\cdot C_P=1$ and $\MM_X(C_P)=3$ in the second case.
Since $\Theta$ satisfies \eqref{eq_lower_bounds}, it follows that $\nu_P\geq0$ for every $P$.
Therefore
\[
\Theta(\eta_X)-\MM_X(\eta_X)=\sum_{P=\{i,j\}}\nu_P\,(D_i\cdot\eta_X)(D_j\cdot\eta_X)\geq0.
\]
Since $D_i\cdot \eta_X>0$ for every $i$ by Lemma~\ref{lemma_positive_degree}, equality holds only if $\nu_P=0$ for every $P$.
In this case $\Theta=\MM_X$.
\end{proof}

\begin{corollary}\label{cor_tensor_invariance}
	If $\Phi$ preserves $c_1$ and $c_2$, then $(\Sym^2\Phi_2)(\MM_X)=\MM_Y$.
\end{corollary}

\begin{proof}
Note that $\mcal S_X$ and $\eta_X$ are defined only in terms of the graded ring $H^*(X;\Z)$ and the classes $c_1(X)$ and $c_2(X)$.
The map $\Phi^\vee$ restricts to a bijection from $N_1(Y)_\Z$ to $N_1(X)_\Z$ with
\[
c_1(X)\cdot\Phi^\vee(C)=c_1(Y)\cdot C\qquad(C\in N_1(Y)_\Z).
\]
Hence $\Sym^2\Phi_2$ preserves the condition \eqref{eq_lower_bounds}.
Since $\Phi$ preserves $c_1$ and $c_2$, the commutativity of \eqref{eq_lift_diagram} gives
\[
\mu_Y((\Sym^2\Phi_2)\Theta)=\Phi_4(\mu_X(\Theta))=\Phi_4(c_1(X)^2-2c_2(X))=c_1(Y)^2-2c_2(Y)\qquad(\Theta\in\mcal S_X).
\]
Thus $\Sym^2\Phi_2$ maps $\mcal S_X$ into $\mcal S_Y$.
The same argument applies to $\Phi^{-1}$, and hence $\Sym^2\Phi_2$ maps $\mcal S_X$ bijectively onto $\mcal S_Y$.
Moreover, Lemma~\ref{lemma_positive_degree} gives
\[
((\Sym^2\Phi_2)\Theta)(\eta_Y)=\Theta(\Phi^\vee(\eta_Y))=\Theta(\eta_X)\qquad(\Theta\in\mcal S_X).
\]
Hence $\Sym^2\Phi_2$ maps the unique minimizer $\MM_X$ in $\mcal S_X$ to the unique minimizer $\MM_Y$ in $\mcal S_Y$.
\end{proof}

\section{Vanishing of higher cohomology}
\label{secVanishingOfHigherCohomology}

Let $X$, $Y$ and $\Phi$ be as in Section~\ref{secTheQuadraticForm}.
In this section, we define the quadratic form $q_X$ on $N^1(X)$ dual to $\MM_X$ and prove that the line bundle $\OO_X(\alpha)$ has no higher cohomology for every $\alpha\in\Pic(X)$ with $q_X(\alpha)\leq1$ (Proposition~\ref{prop_vanishing}).
Later, we use this vanishing to prove that the spaces of global sections of $\OO_X(\alpha)$ and $\OO_Y(\Phi(\alpha))$ have the same dimension (Lemma~\ref{lemma_section_counts}), which is essential for the proof of Theorem~\ref{thm_main}.

We denote by
\[
\MM_X(C,C')=\sum_i(D_i\cdot C)(D_i\cdot C')\qquad(C,C'\in N_1(X))
\]
the symmetric bilinear form on $N_1(X)$ associated with $\MM_X$.
Since $\MM_X$ is positive definite, for each $\alpha\in N^1(X)$ there is a unique $C_\alpha\in N_1(X)$ such that $\alpha\cdot C=\MM_X(C_\alpha,C)$ for every $C\in N_1(X)$.
We define the quadratic form $q_X$ on $N^1(X)$ dual to $\MM_X$ by $q_X(\alpha)=\MM_X(C_\alpha)$.
Since $\alpha\mapsto C_\alpha$ is a linear isomorphism, $q_X$ is also positive definite.
By the Cauchy--Schwarz inequality for $\MM_X$, we have $(\alpha\cdot C)^2=\MM_X(C_\alpha,C)^2\leq q_X(\alpha)\MM_X(C)$ with equality for $C=C_\alpha$.
Hence
\begin{equation}\label{eq_dual_variational}
q_X(\alpha)=\max_{0\neq C\in N_1(X)}\frac{(\alpha\cdot C)^2}{\MM_X(C)},\qquad |\alpha\cdot C|\leq\sqrt{q_X(\alpha)\MM_X(C)}.
\end{equation}

In coordinates, let $(\beta_1,\ldots,\beta_s)$ be a basis of $N^1(X)$ and let $(\beta_1^\vee,\ldots,\beta_s^\vee)$ be the dual basis of $N_1(X)$.
Let $G=\bigl(\MM_X(\beta_a^\vee,\beta_b^\vee)\bigr)_{a,b}$ be the matrix of $\MM_X$ with respect to the dual basis.
Then $G$ is also the matrix of the isomorphism $N_1(X)\to N^1(X)$ given by $C_\alpha\mapsto\alpha$ since $\alpha\cdot\beta_a^\vee=\MM_X(C_\alpha,\beta_a^\vee)$ for every $a$.
Hence if ${\bf x}\in\R^s$ is the coordinate vector of $\alpha$, then $G^{-1}{\bf x}$ is the coordinate vector of $C_\alpha$ and
\[
q_X(\alpha)=\MM_X(C_\alpha)=(G^{-1}{\bf x})^{\mathsf T}G\,(G^{-1}{\bf x})={\bf x}^{\mathsf T}G^{-1}{\bf x}.
\]
Therefore $G^{-1}$ is the matrix of $q_X$ with respect to the basis $(\beta_1,\ldots,\beta_s)$.

\begin{example}\label{example_F1_quadratic}
	Let $X=\F_1$ be as in Example~\ref{example_F1_kernel}.
	The dual basis of the basis $(F,S)$ of $N^1(X)$ is $([S]+[F],[F])$.
	Since $\MM_X=\sum_iD_i\odot D_i$ with $(D_1,D_2,D_3,D_4)=(F,S,F,S+F)$, the matrix of $\MM_X$ is
	\[
	G=\begin{pmatrix}1&0\\0&0\end{pmatrix}+\begin{pmatrix}0&0\\0&1\end{pmatrix}+\begin{pmatrix}1&0\\0&0\end{pmatrix}+\begin{pmatrix}1&1\\1&1\end{pmatrix}=\begin{pmatrix}3&1\\1&2\end{pmatrix},\qquad G^{-1}=\frac15\begin{pmatrix}2&-1\\-1&3\end{pmatrix}.
	\]
	Hence $q_X(aF+bS)=\frac15(2a^2-2ab+3b^2)$, and in particular $q_X(F)=\frac25$ and $q_X(S)=q_X(S+F)=\frac35$.
\end{example}

\begin{lemma}\label{lemma_short_divisors}
	We have $q_X(D_i^X)<1$ for every $i$.
	If $\Phi$ preserves $c_1$ and $c_2$, then $q_Y(\Phi(\alpha))=q_X(\alpha)$ for every $\alpha\in N^1(X)$.
\end{lemma}

\begin{proof}
For $C\in N_1(X)$, we have $(D_i\cdot C)^2\leq\sum_j(D_j\cdot C)^2=\MM_X(C)$.
Hence $q_X(D_i)\leq1$ by \eqref{eq_dual_variational}.
Suppose that $q_X(D_i)=1$, and let $C\neq0$ attain the maximum in \eqref{eq_dual_variational} for $\alpha=D_i$.
Then $D_j\cdot C=0$ for every $j\neq i$, and \eqref{eq_curve_coordinates} gives $(D_i\cdot C)u_i=0$.
Thus $D_j\cdot C=0$ for every $j$, which contradicts $C\neq0$ since the $D_j$ span $N^1(X)$.

We prove the second assertion.
For $C\in N_1(Y)$, we have $\MM_Y(C)=((\Sym^2\Phi_2)(\MM_X))(C)=\MM_X(\Phi^\vee(C))$ by Corollary~\ref{cor_tensor_invariance}.
Moreover, $\Phi(\alpha)\cdot C=\alpha\cdot\Phi^\vee(C)$ by the definition of $\Phi^\vee$.
Since $\Phi^\vee\colon N_1(Y)\to N_1(X)$ is an isomorphism, \eqref{eq_dual_variational} gives
\[
q_Y(\Phi(\alpha))=\max_{0\neq C\in N_1(Y)}\frac{(\Phi(\alpha)\cdot C)^2}{\MM_Y(C)}=\max_{0\neq C\in N_1(Y)}\frac{(\alpha\cdot\Phi^\vee(C))^2}{\MM_X(\Phi^\vee(C))}=q_X(\alpha).\qedhere
\]
\end{proof}

Let $Z=\{ \sum_it_iD_i ~|~ 0\leq t_i\leq1 \}\subset N^1(X)$.
For $C\in N_1(X)$, maximizing each $t_i$ separately gives
\[
\max_{z\in Z}z\cdot C=\sum_i\max\{D_i\cdot C,0\}.
\]

\begin{lemma}\label{lemma_support_bound}
	For every nonzero $C\in\NE(X)$, we have $\sqrt{\MM_X(C)}<\max_{z\in Z}z\cdot C$.
\end{lemma}

\begin{proof}
Let $a_i=D_i\cdot C$ and put
\[
a_+=\sum_i\max\{a_i,0\},\qquad a_-=\sum_i\max\{-a_i,0\},\qquad k=c_1(X)\cdot C=a_+-a_-.
\]
Since $a_+=\max_{z\in Z}z\cdot C$, it suffices to prove that $\MM_X(C)<a_+^2$.

Note that $k>0$ since $c_1(X)$ is ample.
By Lemma~\ref{lemma_subtract_one}, we have $a_i\leq k$ for every $i$.
Hence the sum of $a_i^2$ over all $i$ with $a_i>0$ is at most $ka_+$.
The sum of $a_i^2$ over all $i$ with $a_i<0$ is at most $a_-^2$.
Therefore
\[
\MM_X(C)=\sum_ia_i^2\leq ka_++a_-^2=a_+^2-ka_-.
\]
If $a_->0$, then $\MM_X(C)<a_+^2$ since $k>0$.

Suppose that $a_-=0$.
Then all $a_i$ are nonnegative, and at least one $a_i$ is positive since $k>0$.
If exactly one $a_i$ were positive, then \eqref{eq_curve_coordinates} would give $a_iu_i=0$, which is impossible.
Thus at least two $a_i$ are positive, and hence $\MM_X(C)=\sum_ia_i^2<(\sum_ia_i)^2=a_+^2$.
\end{proof}

\begin{proposition}\label{prop_ellipsoid_ample}
	For every $\alpha\in N^1(X)$ with $q_X(\alpha)\leq1$, there exist $t_1,\ldots,t_r\in[0,1]$ such that $\alpha+\sum_it_iD_i$ is ample.
\end{proposition}

\begin{proof}
Since $\Amp(X)$ is nonempty, open and convex and $Z$ is convex, the set
\[
U=\{ \alpha'-z ~|~ \alpha'\in\Amp(X),\ z\in Z \}
\]
is also nonempty, open and convex.
Suppose that $\alpha\notin U$.
By the separation theorem \cite[Theorem~11.3]{Rockafellar}, there is a nonzero $C\in N_1(X)$ such that $\alpha\cdot C\leq(\alpha'-z)\cdot C$ for all $\alpha'\in\Amp(X)$ and $z\in Z$.
Replacing $\alpha'$ by $s\alpha'$ with $s\to\infty$ shows that $\alpha'\cdot C\geq0$ for every $\alpha'\in\Amp(X)$, and hence $C\in\NE(X)$ by \eqref{eq_cone_duality}.
Letting $s\to0$, we obtain $\alpha\cdot C\leq-\max_{z\in Z}z\cdot C$.
On the other hand, \eqref{eq_dual_variational} and Lemma~\ref{lemma_support_bound} give
\[
\alpha\cdot C\geq-\sqrt{q_X(\alpha)\MM_X(C)}\geq-\sqrt{\MM_X(C)}>-\max_{z\in Z}z\cdot C,
\]
which is a contradiction.
Hence $\alpha\in U$, and therefore $\alpha+z$ is ample for some $z\in Z$.
\end{proof}

We also need the following vanishing theorem of Musta\c{t}\u{a}.

\begin{theorem}[{\cite[Theorem~0.1]{Mustata}}]\label{thm_mustata}
	Let $X$ be a complete toric variety with torus-invariant prime divisors $D_1,\ldots,D_r$ and let $D$ be a torus-invariant Weil divisor.
	If there are rational numbers $0\leq t_i\leq1$ such that $D+\sum_it_iD_i$ is an ample $\Q$-Cartier divisor, then $H^j(X,\OO_X(D))=0$ for every $j>0$.
\end{theorem}

We are now ready to prove the main result of this section.

\begin{proposition}\label{prop_vanishing}
	For every $\alpha\in \Pic(X)$ with $q_X(\alpha)\leq1$, we have $H^j(X,\OO_X(\alpha))=0$ for every $j>0$.
\end{proposition}

\begin{proof}
Let $W=\{ t\in\R^r ~|~ \alpha+\sum_it_iD_i\in\Amp(X) \}$, which is open since $\Amp(X)$ is open.
By Proposition~\ref{prop_ellipsoid_ample}, the set $W$ contains a point of $[0,1]^r$.
Since every neighborhood of this point meets $(0,1)^r$, the open set $W\cap(0,1)^r$ is nonempty.
Therefore $W\cap(0,1)^r$ contains a rational point $t\in\Q^r$, and hence $\alpha+\sum_it_iD_i$ is ample.
Let $D$ be a torus-invariant divisor of class $\alpha$, which exists by \eqref{eq_divisor_sequence}.
Since $X$ is smooth, $D+\sum_it_iD_i$ is $\Q$-Cartier.
Hence $H^j(X,\OO_X(D))=0$ for $j>0$ by Theorem~\ref{thm_mustata}.
\end{proof}

\section{Proof of Theorem~\ref{thm_main}}
\label{secRecoveringTheDivisorClassesAndTheFan}

In this section, we prove that $\Phi$ maps the multiset $\{D_i^X\}$ onto $\{D_j^Y\}$ (Theorem~\ref{thm_multiset}).
We then recover the fan from this multiset and complete the proof of Theorem~\ref{thm_main}.

From now on, we assume \eqref{eq_Phi_hypothesis}.
By the Hirzebruch--Riemann--Roch theorem \cite[Chapter~13]{CLS},
\begin{equation}\label{eq_RR}
\chi(X,\OO_X(\alpha))=\int_Xe^\alpha\Td(TX)\qquad(\alpha\in \Pic(X)).
\end{equation}
The same formula holds for $Y$.

\begin{lemma}\label{lemma_section_counts}
	For every $\alpha\in \Pic(X)$ with $q_X(\alpha)\leq1$, we have $h^0(X,\OO_X(\alpha))=h^0(Y,\OO_Y(\Phi(\alpha)))$.
\end{lemma}

\begin{proof}
Since $\Phi$ is a ring isomorphism, \eqref{eq_Phi_hypothesis} gives $\Phi(e^\alpha\Td(TX))=e^{\Phi(\alpha)}\Td(TY)$.
Hence Lemma~\ref{lemma_positive_degree} and \eqref{eq_RR} give
\[
\chi(Y,\OO_Y(\Phi(\alpha)))=\int_Y\Phi\bigl(e^\alpha\Td(TX)\bigr)=\int_Xe^\alpha\Td(TX)=\chi(X,\OO_X(\alpha)).
\]
Since $q_Y(\Phi(\alpha))=q_X(\alpha)\leq1$ by Lemma~\ref{lemma_short_divisors}, Proposition~\ref{prop_vanishing} applies to both $\OO_X(\alpha)$ and $\OO_Y(\Phi(\alpha))$.
Hence $\chi(X,\OO_X(\alpha))=h^0(X,\OO_X(\alpha))$ and $\chi(Y,\OO_Y(\Phi(\alpha)))=h^0(Y,\OO_Y(\Phi(\alpha)))$.
\end{proof}

Recall that the total coordinate ring (the Cox ring) of $X$ is the polynomial ring $\C[x_1,\ldots,x_r]$ graded by $\deg x_i=D_i\in \Pic(X)$.
The homogeneous component of degree $\alpha$ is isomorphic to $H^0(X,\OO_X(\alpha))$ by \cite[Proposition~1.1]{Cox} (see also \cite[\S5.3]{CLS}).
Thus $h^0(X,\OO_X(\alpha))$ is the number of monomials of degree $\alpha$ in $x_1,\ldots,x_r$.
Note that distinct divisors with the same class give distinct variables of the same degree.
In terms of generating functions, we have
\begin{equation}\label{eq_cox_Hilbert}
\sum_{\alpha\in \Pic(X)}h^0(X,\OO_X(\alpha))\,{\bf t}^\alpha=\prod_{i=1}^r\bigl(1-{\bf t}^{D_i}\bigr)^{-1},
\end{equation}
where the ${\bf t}^\alpha$ are formal symbols with ${\bf t}^\alpha{\bf t}^{\alpha'}={\bf t}^{\alpha+\alpha'}$.
The coefficient of each ${\bf t}^\alpha$ is finite since $D_i\cdot \eta_X>0$ for all $i$ by Lemma~\ref{lemma_positive_degree}.

\begin{theorem}\label{thm_multiset}
	Under \eqref{eq_Phi_hypothesis}, the multisets $\{\Phi(D_i^X)\}$ and $\{D_j^Y\}$ in $\Pic(Y)$ coincide.
\end{theorem}

\begin{proof}
Let $\mathcal A=\{D_j^Y\}$ and $\mathcal B=\{\Phi(D_i^X)\}$, regarded as multisets in $\Pic(Y)$.
For $w\in \Pic(Y)$, we denote by $\mult_{\mathcal A}(w)$ and $\mult_{\mathcal B}(w)$ the multiplicities of $w$ in $\mathcal A$ and in $\mathcal B$, respectively.
Here the multiplicity is zero if $w$ is not contained in the multiset.
For $\alpha\in\Pic(Y)$, let $h_{\mathcal A}(\alpha)$ be the number of monomials of degree $\alpha$ in variables with degrees given by $\mathcal A$, and define $h_{\mathcal B}(\alpha)$ similarly.
Then $h_{\mathcal A}(\alpha)=h^0(Y,\OO_Y(\alpha))$ by \eqref{eq_cox_Hilbert} for $Y$.
Applying $\Phi$ to the degrees in \eqref{eq_cox_Hilbert} for $X$, we also have $h_{\mathcal B}(\alpha)=h^0(X,\OO_X(\Phi^{-1}(\alpha)))$.
If $q_Y(\alpha)\leq1$, then $q_X(\Phi^{-1}(\alpha))=q_Y(\alpha)\leq1$ by Lemma~\ref{lemma_short_divisors}, and hence $h_{\mathcal A}(\alpha)=h_{\mathcal B}(\alpha)$ by Lemma~\ref{lemma_section_counts}.

Suppose that $\mathcal A\neq\mathcal B$.
Among the finitely many classes $w$ with $\mult_{\mathcal A}(w)\neq\mult_{\mathcal B}(w)$, choose $\alpha$ such that $\alpha\cdot \eta_Y$ is minimal.
Then $\alpha$ is contained in $\mathcal A$ or $\mathcal B$.
By Lemma~\ref{lemma_short_divisors}, we have $q_Y(D_j^Y)<1$ and $q_Y(\Phi(D_i^X))=q_X(D_i^X)<1$ for all $i$ and $j$.
Hence $q_Y(\alpha)<1$, and therefore $h_{\mathcal A}(\alpha)=h_{\mathcal B}(\alpha)$.

We compare the monomials of degree $\alpha$ according to the number of factors.
By Lemma~\ref{lemma_positive_degree}, we have $D_j^Y\cdot\eta_Y>0$ and $\Phi(D_i^X)\cdot\eta_Y=D_i^X\cdot\eta_X>0$ for all $i$ and $j$.
Hence every variable in a monomial of degree $\alpha$ with at least two factors has degree $w$ with $0<w\cdot \eta_Y<\alpha\cdot \eta_Y$.
By the choice of $\alpha$, each such $w$ satisfies $\mult_{\mathcal A}(w)=\mult_{\mathcal B}(w)$.
Thus the number of monomials of degree $\alpha$ with at least two factors is the same for $\mathcal A$ and $\mathcal B$.
The monomials of degree $\alpha$ with exactly one factor are the variables of degree $\alpha$, and the numbers of these variables are $\mult_{\mathcal A}(\alpha)$ and $\mult_{\mathcal B}(\alpha)$, respectively.
Therefore
\[
h_{\mathcal A}(\alpha)-\mult_{\mathcal A}(\alpha)=h_{\mathcal B}(\alpha)-\mult_{\mathcal B}(\alpha).
\]
Since $h_{\mathcal A}(\alpha)=h_{\mathcal B}(\alpha)$, we have $\mult_{\mathcal A}(\alpha)=\mult_{\mathcal B}(\alpha)$, which contradicts the choice of $\alpha$.
\end{proof}

\begin{example}\label{example_F1}
	We illustrate the argument in the proof of Theorem~\ref{thm_multiset} for $X=\F_1$.
	Let $S$ be the $(-1)$-curve and $F$ a fiber as in Example~\ref{example_F1_kernel}.
	By Example~\ref{example_F1_quadratic}, we have
	\[
	10\,q_X(aF+bS)=(2a-b)^2+5b^2,\qquad (aF+bS)\cdot\eta_X=2a+b.
	\]
	Hence $S$, $F$ and $S+F$ are the only classes $\alpha\in\Pic(X)$ with $q_X(\alpha)<1$ and $\alpha\cdot\eta_X>0$.
	By Lemmas~\ref{lemma_positive_degree} and \ref{lemma_short_divisors}, every variable of the Cox ring of $X$ has one of these three degrees.
	A direct computation using \eqref{eq_RR} and Proposition~\ref{prop_vanishing} gives $h^0(X,\OO_X(\alpha))=1,2,3$ for $\alpha=S,F,S+F$, respectively.

	We determine the number of variables of each degree $\alpha$ in increasing order of $\alpha\cdot\eta_X$, which is equal to $1,2,3$ for $\alpha=S,F,S+F$, respectively.
	Every monomial of degree $S$ is a variable since $S\cdot\eta_X$ is the smallest.
	Thus there is exactly one variable $x$ of degree $S$.
	Since no power of $x$ has degree $F$, every monomial of degree $F$ is also a variable.
	Thus there are exactly two variables $y_1$ and $y_2$ of degree $F$.
	The monomials of degree $S+F$ with at least two factors are $xy_1$ and $xy_2$.
	Thus there is exactly $3-2=1$ variable of degree $S+F$.
	This agrees with $(D_1,D_2,D_3,D_4)=(F,S,F,S+F)$.
\end{example}

We now complete the proof of Theorem~\ref{thm_main} by recovering the fan from Theorem~\ref{thm_multiset}.

\begin{proof}[Proof of Theorem~\ref{thm_main}]
The implication (1)$\Rightarrow$(2) holds since the Todd class is a polynomial in the Chern classes with rational coefficients, and (3)$\Rightarrow$(1) follows from the naturality of Chern classes.
Thus it is enough to prove (2)$\Rightarrow$(3).

By Theorem~\ref{thm_multiset}, $X$ and $Y$ have the same number $r$ of torus-invariant prime divisors, and there is a permutation $\pi$ of $\{1,\ldots,r\}$ with $\Phi(D_i^X)=D_{\pi(i)}^Y$ for every $i$.
For $Z=X,Y$, let $M_Z$ be the character lattice of $Z$ and let $N_Z$ be the dual lattice of $M_Z$.
We denote by $\iota_Z\colon M_Z\to\Z^r$ and $p_Z\colon\Z^r\to\Pic(Z)$ the maps in \eqref{eq_divisor_sequence} for $Z$.
Let $\Pi\colon\Z^r\to\Z^r$ be the permutation matrix with $\Pi({\bf e}_i)={\bf e}_{\pi(i)}$.
Then $p_Y\circ\Pi=\Phi\circ p_X$, and hence $\Pi$ maps $\ker p_X$ onto $\ker p_Y$.
Since $\ker p_X=\iota_X(M_X)$ and $\ker p_Y=\iota_Y(M_Y)$ by the exactness of \eqref{eq_divisor_sequence}, the map $\Pi$ restricts to an isomorphism $\psi\colon M_X\to M_Y$.
In other words, we have the commutative diagram
\[
\begin{tikzcd}
0 \arrow[r] & M_X \arrow[r, "\iota_X"] \arrow[d, "\psi"'] & \Z^r \arrow[r, "p_X"] \arrow[d, "\Pi"] & \Pic(X) \arrow[r] \arrow[d, "\Phi"] & 0 \\
0 \arrow[r] & M_Y \arrow[r, "\iota_Y"'] & \Z^r \arrow[r, "p_Y"'] & \Pic(Y) \arrow[r] & 0
\end{tikzcd}
\]
with exact rows.

Let $g=\psi^\vee\colon N_Y\to N_X$ be the dual map of $\psi$.
By the commutativity of the left square, we have
\[
\pair{\psi(m)}{u^Y_{\pi(i)}}=\bigl(\Pi(\iota_X(m))\bigr)_{\pi(i)}=\pair{m}{u^X_i}\qquad(m\in M_X),
\]
where $(\,\cdot\,)_j$ denotes the $j$-th coordinate in $\Z^r$.
Hence $g(u_{\pi(i)}^Y)=u_i^X$ for every $i$.
Since $\Phi$ is a ring isomorphism with $\Phi(\prod_{i\in I}D_i^X)=\prod_{i\in I}D_{\pi(i)}^Y$, Lemma~\ref{lemma_cone_detection} implies that $I$ spans a cone of $\Sigma_X$ if and only if $\pi(I)$ spans a cone of $\Sigma_Y$.
Thus $g$ maps the fan $\Sigma_Y$ onto $\Sigma_X$ and induces a toric isomorphism $f\colon Y\to X$ \cite[Theorem~3.3.4]{CLS}.
Since $g(u_{\pi(i)}^Y)=u_i^X$, the divisor $f^{-1}(D_i^X)$ is equal to $D_{\pi(i)}^Y$, and hence we have $f^*(D_i^X)=\Phi(D_i^X)$ for all $i$.
Therefore $f^*=\Phi$ since $H^*(X;\Z)$ is generated by the $D_i^X$.
\end{proof}

\begin{remark}\label{remark_weaker}
	The proof of Theorem~\ref{thm_main} uses only the following two properties of the graded ring isomorphism $\Phi$.
	First, $\Phi$ preserves $c_1$ and $c_2$.
	Second, $\chi(X,\OO_X(\alpha))=\chi(Y,\OO_Y(\Phi(\alpha)))$ for every $\alpha\in \Pic(X)$ with $q_X(\alpha)\leq1$.
	In fact, if $n\leq4$, then every graded ring isomorphism $\Phi$ preserving $c_1$ and $c_2$ also preserves the Todd class.
	To see this, note that $\Td_k$ is a polynomial in $c_1$ and $c_2$ for $k\leq3$ by \eqref{eq_Todd_definition}, and hence $\Phi(\Td_k(TX))=\Td_k(TY)$ for $k\leq3$.
	If $n=4$, then $\int_X\Td_4(TX)=\chi(X,\OO_X)=1=\int_Y\Td_4(TY)$ by \eqref{eq_RR} and Proposition~\ref{prop_vanishing}.
	Hence $\Phi(\Td_4(TX))=\Td_4(TY)$ by Lemma~\ref{lemma_positive_degree}.
\end{remark}

The formulation in terms of the Todd class is particularly useful for homeomorphisms since the Todd class is determined by $c_1$ and the rational Pontryagin classes.

\begin{corollary}\label{cor_topological}
	Let $\tau\colon Y\to X$ be a homeomorphism between smooth toric Fano varieties with $\tau^*c_1(X)=c_1(Y)$.
	Then there is a toric isomorphism $f\colon Y\to X$ with $f^*=\tau^*$ on $H^*(X;\Z)$.
\end{corollary}

\begin{proof}
For a complex vector bundle $E$ with Chern roots $\gamma_j$, we have
\[
\Td(E)=e^{c_1(E)/2}\prod_j\frac{\gamma_j/2}{\sinh(\gamma_j/2)}.
\]
The product over $j$ is a polynomial with rational coefficients in the Pontryagin classes of the underlying real bundle \cite[\S15]{MS}.
Since rational Pontryagin classes are topological invariants \cite{Novikov}, $\tau^*$ maps the rational Pontryagin classes of $X$ to those of $Y$.
Hence $\tau^*\Td(TX)=\Td(TY)$, and the result follows from Theorem~\ref{thm_main}.
\end{proof}

\section{Proof of Theorem~\ref{thm_McDuff}}
\label{secProofsOfTheoremAAndCorollaryC}

In this section, we deduce Theorem~\ref{thm_McDuff} from Theorem~\ref{thm_main} by showing that toric isomorphisms preserving the symplectic class give rise to symplectomorphisms (Lemma~\ref{lemma_moser}).
We also describe the action of symplectomorphisms on integral cohomology (Proposition~\ref{prop_image}), which is used in the proof of Corollary~\ref{cor_mcg}.

Let $\rho$ be a toric structure on a closed connected symplectic manifold $(M,\omega)$ of dimension $2n$.
By the Delzant construction \cite{Delzant} and \cite[\S\S1--2]{Guillemin}, there is a $\rho$-invariant integrable complex structure $J$ compatible with $\omega$ such that $(M,J)$ is a smooth projective toric variety and the complex torus of $(M,J)$ contains $\rho(T^n)$ as the maximal compact subgroup.
The fan of $(M,J)$ is the inward normal fan of the moment polytope, and lies in $N_\R$ for the lattice $N$ given by the kernel of the exponential map from the Lie algebra of $T^n$ to $T^n$.
We denote this toric variety by $X_\rho$.
Recall that the space of $\omega$-compatible almost complex structures is contractible \cite{MSa}.
In particular, the total Chern class of $TM$ does not depend on the choice of an $\omega$-compatible almost complex structure.

The following lemma is a standard application of the equivariant Moser argument.

\begin{lemma}\label{lemma_moser}
	Let $\rho_0$ and $\rho_1$ be toric structures on $(M,\omega)$, and suppose that there is a toric isomorphism $f\colon X_{\rho_0}\to X_{\rho_1}$ with $f^*[\omega]=[\omega]$.
	Then there is a symplectomorphism $\Psi$ of $(M,\omega)$ such that $\Psi^*=f^*$ on $H^*(M;\Z)$ and $\Psi$ satisfies \eqref{eq_equivalence} for some automorphism $\phi$ of $T^n$.
\end{lemma}

\begin{proof}
The isomorphism of complex tori induced by $f$ maps the maximal compact subgroup $\rho_0(T^n)$ onto $\rho_1(T^n)$.
Hence there is an automorphism $\phi$ of $T^n$ with $f(\rho_0(t)x)=\rho_1(\phi(t))f(x)$.
In particular, $f^*\omega$ is $\rho_0$-invariant.
Since $f$ is biholomorphic, both $\omega$ and $f^*\omega$ are K\"ahler forms on $X_{\rho_0}$.
Hence $\omega_s=(1-s)\omega+sf^*\omega$ is a $\rho_0$-invariant K\"ahler form for every $s\in[0,1]$.
Since $f^*\omega-\omega$ is exact, averaging a primitive over $T^n$ gives a $\rho_0$-invariant $1$-form $\theta$ with $d\theta=f^*\omega-\omega$.
Then the vector field $V_s$ defined by $\iota_{V_s}\omega_s=-\theta$ is $\rho_0$-invariant.
By Moser's argument \cite{Moser}, the flow of $V_s$ gives an isotopy $\zeta_s$ commuting with $\rho_0$ such that $\zeta_0=\mathrm{id}$ and $\zeta_s^*\omega_s=\omega$.

Put $\Psi=f\circ\zeta_1$.
Then $\Psi^*\omega=\zeta_1^*\omega_1=\omega$, and $\Psi(\rho_0(t)x)=f(\rho_0(t)\zeta_1(x))=\rho_1(\phi(t))\Psi(x)$.
Hence $\Psi$ is a symplectomorphism satisfying \eqref{eq_equivalence}.
Since $\zeta_1$ is isotopic to the identity, we have $\Psi^*=f^*$ on $H^*(M;\Z)$.
\end{proof}

We now prove Theorem~\ref{thm_McDuff}.

\begin{proof}[Proof of Theorem~\ref{thm_McDuff}]
Let $\rho_0$ and $\rho_1$ be toric structures on a closed connected monotone symplectic manifold $(M,\omega)$ with $[\omega]=\lambda c_1(TM)$ for some $\lambda>0$.
Let $X_i=X_{\rho_i}$ for $i=0,1$.
The underlying smooth manifold of both $X_0$ and $X_1$ is $M$.
Since both complex structures are compatible with $\omega$, we have $c(TX_0)=c(TX_1)$ in $H^*(M;\Z)$.
Moreover, $c_1(X_i)=\lambda^{-1}[\omega]$ is a K\"ahler class on $X_i$.
In particular, $c_1(X_i)$ is positive on every torus-invariant curve.
Hence $X_i$ is Fano by \cite[Theorem~6.3.13]{CLS}.
By Theorem~\ref{thm_main} applied to the identity $H^*(X_1;\Z)\to H^*(X_0;\Z)$ of $H^*(M;\Z)$, there is a toric isomorphism $f\colon X_0\to X_1$ with $f^*=\mathrm{id}$.
In particular, $f^*[\omega]=[\omega]$.
By Lemma~\ref{lemma_moser}, there is a symplectomorphism $\Psi$ satisfying \eqref{eq_equivalence} and $\Psi^*=f^*=\mathrm{id}$ on $H^*(M;\Z)$.
\end{proof}

The monotonicity of $(M,\omega)$ is used in the above proof only to show that $X_0$ and $X_1$ are Fano.
Hence we obtain the following generalization of Theorem~\ref{thm_McDuff}.

\begin{corollary}\label{cor_fano}
	Let $(M,\omega)$ be a closed connected symplectic manifold, and let $\rho_0$ and $\rho_1$ be toric structures on $(M,\omega)$ such that $X_{\rho_0}$ and $X_{\rho_1}$ are Fano.
	Then $\rho_0$ and $\rho_1$ are equivalent.
	Moreover, the symplectomorphism $\Psi$ in \eqref{eq_equivalence} can be chosen to act trivially on $H^*(M;\Z)$.
\end{corollary}

\begin{proof}
Since the complex structures of $X_{\rho_0}$ and $X_{\rho_1}$ are compatible with $\omega$, we have $c(TX_{\rho_0})=c(TX_{\rho_1})$ in $H^*(M;\Z)$.
By Theorem~\ref{thm_main}, there is a toric isomorphism $f\colon X_{\rho_0}\to X_{\rho_1}$ with $f^*=\mathrm{id}$ on $H^*(M;\Z)$.
Then $f^*[\omega]=[\omega]$, and the result follows from Lemma~\ref{lemma_moser}.
\end{proof}

For example, let $\kappa>1$ and consider the $\lceil\kappa\rceil$ inequivalent toric structures on $S^2\times S^2$ with area ratio $\kappa$ \cite[Theorem~2]{Karshon}.
The associated toric varieties are the Hirzebruch surfaces $\F_{2k}$ with $0\leq k<\kappa$, and only $\F_0=\p^1\times\p^1$ is Fano.

\begin{proposition}\label{prop_image}
	Let $\rho$ be a toric structure on a closed connected monotone symplectic manifold $(M,\omega)$, and let $\Sigma$ be the fan of $X=X_\rho$.
	Then the image of $\Symp(M,\omega)$ under the homomorphism $\Psi\mapsto(\Psi^{-1})^*$ to the automorphism group of $H^*(M;\Z)$ is the group of graded ring automorphisms preserving $c(TM)$.
	Moreover, a graded ring automorphism of $H^*(M;\Z)$ preserves $c(TM)$ if and only if it is equal to $f^*$ for a toric automorphism $f$ of $X$ induced by an automorphism of $N$ preserving $\Sigma$.
\end{proposition}

\begin{proof}
As in the proof of Theorem~\ref{thm_McDuff}, the variety $X$ is Fano and $c(TX)=c(TM)$.
A symplectomorphism pulls back an $\omega$-compatible almost complex structure to an $\omega$-compatible one, and hence the induced action on cohomology preserves $c(TM)$.
The pullback under a toric automorphism induced by an automorphism of $N$ preserving $\Sigma$ preserves $c(TM)$ by naturality.
Conversely, let $\Phi$ be a graded ring automorphism of $H^*(M;\Z)$ preserving $c(TM)$.
By Theorem~\ref{thm_main}, we have $\Phi=f^*$ for a toric automorphism $f$ of $X$, which is induced by an automorphism of $N$ preserving $\Sigma$.
Let $[\omega]=\lambda c_1(TM)$ with $\lambda>0$.
Since $f^*[\omega]=\lambda\Phi(c_1(TM))=[\omega]$, Lemma~\ref{lemma_moser} applied to $\rho_0=\rho_1=\rho$ gives a symplectomorphism $\Psi$ with $\Psi^*=\Phi$.
Then $\Psi^{-1}$ is mapped to $\Phi$ under the homomorphism in the statement.
\end{proof}

\section{The symplectic mapping class group}
\label{secMappingClassGroup}

Let $(M,\omega)$ be a closed connected monotone symplectic toric manifold of dimension $2n$.
Recall that $\Symp_h(M,\omega)$ denotes the subgroup of $\Symp(M,\omega)$ consisting of the symplectomorphisms acting trivially on $H^*(M;\Z)$.
In this section, we prove Corollary~\ref{cor_mcg} and show that the quotient map $\pi_0\Symp(M,\omega)\to\pi_0\Symp(M,\omega)/\pi_0\Symp_h(M,\omega)$ splits, i.e., there is an isomorphism
\[
\pi_0\Symp(M,\omega)\cong\pi_0\Symp_h(M,\omega)\rtimes\bigl(\Aut(X)/\Aut^0(X)\bigr),
\]
where $X$ is the smooth toric Fano variety in Corollary~\ref{cor_mcg} (Proposition~\ref{prop_split}).
Finally, we describe the conjugacy classes of $n$-dimensional tori in $\Ham(M,\omega)$ in terms of $\pi_0\Symp_h(M,\omega)$ (Corollary~\ref{cor_ham}).

Let $X$ be a smooth toric Fano variety with fan $\Sigma$ in $N_\R$.
We denote by $\Aut(X)$ the automorphism group of $X$ as a variety and by $\Aut^0(X)$ the identity component of $\Aut(X)$.
We also denote the group of automorphisms of $N$ preserving $\Sigma$ by $\Aut(\Sigma)$.
Each $g\in\Aut(\Sigma)$ induces a toric automorphism $f_g$ of $X$ and a permutation $\pi_g$ of $\{1,\ldots,r\}$ with $g(u_i)=u_{\pi_g(i)}$, and hence $f_g$ maps $D_i$ onto $D_{\pi_g(i)}$.
We partition $\{1,\ldots,r\}$ into subsets $R_1,\ldots,R_s$ so that $i$ and $j$ lie in the same subset if and only if $D_i=D_j$ in $\Pic(X)$.
We use the following facts due to Demazure \cite{Demazure} and Cox \cite[Proposition~4.3 and Corollary~4.7]{Cox}, where the proof of \cite[Proposition~4.3]{Cox} is corrected in \cite{CoxErratum}.
\begin{enumerate}
	\item The group $\Aut(X)$ is generated by $\Aut^0(X)$ and the $f_g$ with $g\in\Aut(\Sigma)$.
	\item If $\pi_g(R_k)=R_k$ for every $k$, then $f_g\in\Aut^0(X)$.
	\item Every permutation of $\{1,\ldots,r\}$ preserving each $R_k$ is equal to $\pi_g$ for a unique $g\in\Aut(\Sigma)$.
	\item The map $g\mapsto f_g$ induces an isomorphism
	\begin{equation}\label{eq_component_group}
	\Aut(\Sigma)\Big/\prod_{k=1}^s\mathfrak S_{R_k}\cong\Aut(X)/\Aut^0(X),
	\end{equation}
	where $\mathfrak S_{R_k}$ denotes the symmetric group on $R_k$ regarded as a subgroup of $\Aut(\Sigma)$ by (3).
\end{enumerate}
Indeed, (1) and (4) are \cite[Corollary~4.7(ii) and (v)]{Cox}.
For (2), recall that $X$ is the quotient of an open subset of $\C^r$ by the group $\mathrm{Hom}(\Pic(X),\C^*)$ \cite[Theorem~2.1]{Cox}.
The linear automorphism of $\C^r$ given by ${\bf e}_i\mapsto{\bf e}_{\pi_g(i)}$ descends to $f_g$.
If $\pi_g(R_k)=R_k$ for every $k$, then this linear automorphism only permutes coordinates of the same degree, and hence defines a graded automorphism of the total coordinate ring.
Since the group of graded automorphisms is connected and surjects onto $\Aut^0(X)$ \cite[Proposition~4.3(i) and Corollary~4.7(iii)]{Cox}, we have $f_g\in\Aut^0(X)$.
Statement (3) is part of \cite[Corollary~4.7(v)]{Cox}, and the uniqueness holds since the $u_i$ span $N_\R$.

We denote by $\Aut_c H^*(X;\Z)$ the group of graded ring automorphisms of $H^*(X;\Z)$ preserving $c(TX)$.
If $X=X_\rho$ for a toric structure $\rho$ on $(M,\omega)$, then $H^*(X;\Z)=H^*(M;\Z)$ and $c(TX)=c(TM)$.
In this case, we also write $\Aut_cH^*(M;\Z)$ for this group.

\begin{proposition}\label{prop_component_group}
	The homomorphism $\Aut(X)\to\Aut_cH^*(X;\Z)$ given by $f\mapsto(f^{-1})^*$ induces an isomorphism from $\Aut(X)/\Aut^0(X)$ onto $\Aut_cH^*(X;\Z)$.
\end{proposition}

\begin{proof}
The image of the homomorphism $f\mapsto(f^{-1})^*$ lies in $\Aut_cH^*(X;\Z)$ by the naturality of Chern classes.
Since $\Aut^0(X)$ is connected, it acts trivially on $H^*(X;\Z)$.
Hence the induced homomorphism on $\Aut(X)/\Aut^0(X)$ is well defined.
To prove the surjectivity, let $\Phi\in\Aut_cH^*(X;\Z)$.
By Theorem~\ref{thm_main} applied to $\Phi^{-1}$, there is a toric automorphism $f$ of $X$ with $f^*=\Phi^{-1}$, and hence $(f^{-1})^*=\Phi$.

To prove the injectivity, suppose that $f\in\Aut(X)$ acts trivially on $H^*(X;\Z)$.
Since $\Aut^0(X)$ is a normal subgroup of $\Aut(X)$, (1) shows that $f=af_g$ for some $a\in\Aut^0(X)$ and $g\in\Aut(\Sigma)$.
Then $f_g$ acts trivially on $H^*(X;\Z)$, and hence $D_{\pi_g(i)}=D_i$ in $\Pic(X)$ for every $i$.
Thus $\pi_g(R_k)=R_k$ for every $k$.
Hence $f_g\in\Aut^0(X)$ by (2), and therefore $f\in\Aut^0(X)$.
\end{proof}

We now prove Corollary~\ref{cor_mcg}.

\begin{proof}[Proof of Corollary~\ref{cor_mcg}]
Let $\rho$ be a toric structure on $(M,\omega)$ and $X=X_\rho$.
By the proof of Theorem~\ref{thm_McDuff}, the isomorphism class of $X$ does not depend on the choice of $\rho$.
Note that the kernel of the homomorphism $\Symp(M,\omega)\to\Aut H^*(M;\Z)$ given by $\Psi\mapsto(\Psi^{-1})^*$ is $\Symp_h(M,\omega)$.
Since $\Symp_0(M,\omega)\subset\Symp_h(M,\omega)$, this homomorphism induces an injective homomorphism from $\pi_0\Symp(M,\omega)/\pi_0\Symp_h(M,\omega)$ to $\Aut H^*(M;\Z)$.
By Proposition~\ref{prop_image}, the image is $\Aut_cH^*(M;\Z)=\Aut_cH^*(X;\Z)$.
Hence the result follows from Proposition~\ref{prop_component_group}.
\end{proof}

\begin{proposition}\label{prop_split}
	Let $(M,\omega)$ and $X$ be as in Corollary~\ref{cor_mcg}.
	Then there is a finite subgroup of $\Symp(M,\omega)$ which maps isomorphically onto $\Aut_cH^*(M;\Z)$ under $\Psi\mapsto(\Psi^{-1})^*$.
	In particular, the quotient map $\pi_0\Symp(M,\omega)\to\pi_0\Symp(M,\omega)/\pi_0\Symp_h(M,\omega)$ splits, and hence
	\[
	\pi_0\Symp(M,\omega)\cong\pi_0\Symp_h(M,\omega)\rtimes\bigl(\Aut(X)/\Aut^0(X)\bigr).
	\]
\end{proposition}

\begin{proof}
We first construct a subgroup $H$ of $\Aut(\Sigma)$ which is mapped isomorphically onto the quotient $\Aut(X)/\Aut^0(X)$, and then realize $H$ as a subgroup of $\Symp(M,\omega)$.

Note that $\Aut(\Sigma)$ is finite since it acts faithfully on the finite set $\{u_1,\ldots,u_r\}$.
For $g\in\Aut(\Sigma)$, the automorphism $f_g$ maps $D_i$ onto $D_{\pi_g(i)}$ and induces an automorphism of $\Pic(X)$.
Hence $\pi_g$ maps each $R_k$ onto some $R_l$.
We fix a total order on each $R_k$ and define $H$ to be the set of all $g\in\Aut(\Sigma)$ such that the bijection $\pi_g\colon R_k\to\pi_g(R_k)$ is order-preserving for every $k$.
Then $H$ is a subgroup of $\Aut(\Sigma)$ since compositions and inverses of order-preserving bijections are order-preserving.
Moreover, we have $H\cap\prod_k\mathfrak S_{R_k}=\{1\}$ since the identity is the only order-preserving permutation of $R_k$.

We claim that $\Aut(\Sigma)=H\cdot\prod_k\mathfrak S_{R_k}$ (see also \cite[Theorem~4.5]{Duncan}).
To see this, let $g\in\Aut(\Sigma)$.
By permuting the elements of each $R_k$ suitably, we obtain a permutation $w$ preserving each $R_k$ such that $\pi_g\circ w$ is order-preserving on each $R_k$.
By (3), there is an element $g'\in\prod_k\mathfrak S_{R_k}$ with $\pi_{g'}=w$.
Then $\pi_{gg'}=\pi_g\circ w$, and hence $gg'\in H$, which proves the claim.
Consequently, $H$ maps isomorphically onto $\Aut(X)/\Aut^0(X)$ by \eqref{eq_component_group}.
It follows from Proposition~\ref{prop_component_group} that the map $h\mapsto(f_h^{-1})^*$ is an isomorphism from $H$ onto $\Aut_cH^*(X;\Z)$.

It remains to realize $H$ as a subgroup of $\Symp(M,\omega)$.
Let $\rho$ be a toric structure on $(M,\omega)$ with $X=X_\rho$, and let $[\omega]=\lambda c_1(TM)$ with $\lambda>0$.
Then $\omega$ is a K\"ahler form on $X$, but $\omega$ is not necessarily invariant under $f_h$ for $h\in H$.
We therefore take the average of $\omega$ over $H$.
For every $h\in H$, the form $f_h^*\omega$ is K\"ahler and cohomologous to $\omega$ since $f_h^*[\omega]=\lambda f_h^*c_1(X)=[\omega]$.
Hence $\bar\omega=|H|^{-1}\sum_{h\in H}f_h^*\omega$ is an $H$-invariant K\"ahler form cohomologous to $\omega$.
As in the proof of Lemma~\ref{lemma_moser}, Moser's argument applied to the path $(1-s)\omega+s\bar\omega$ gives a diffeomorphism $\zeta$ isotopic to the identity with $\zeta^*\bar\omega=\omega$.
Since $f_h$ preserves $\bar\omega$, the conjugate $\zeta^{-1}f_h\zeta$ preserves $\omega$.
Thus we obtain an injective homomorphism $H\to\Symp(M,\omega)$ given by $h\mapsto\zeta^{-1}f_h\zeta$.
Moreover, $\zeta^{-1}f_h\zeta$ and $f_h$ induce the same automorphism of $H^*(M;\Z)$ since $\zeta$ is isotopic to the identity.
Therefore the image of $H$ is a finite subgroup of $\Symp(M,\omega)$ which maps isomorphically onto $\Aut_cH^*(M;\Z)$ under $\Psi\mapsto(\Psi^{-1})^*$.

Finally, the composition of the inclusion of this finite subgroup with the projection $\Symp(M,\omega)\to\pi_0\Symp(M,\omega)$ gives a section of the quotient map in Corollary~\ref{cor_mcg}.
Hence the quotient map splits, and the last assertion follows from Corollary~\ref{cor_mcg}.
\end{proof}

The group $\Aut(\Sigma)$ can be interpreted as the symmetry group of the moment polytope.
Indeed, since $(M,\omega)$ is monotone, the moment polytope is defined up to translation by the inequalities $\langle x,u_i\rangle\geq-\kappa$ for $i=1,\ldots,r$, where $\kappa>0$ does not depend on $i$.
Hence an automorphism of $N$ preserves $\Sigma$ if and only if the dual automorphism preserves this polytope.
The realization of the symmetry group of a moment polytope as a subgroup of $\Symp(M,\omega)$ is also considered in \cite[Lemma~4.3 and Corollary~4.4]{BKM}.

\begin{example}\label{example_component_group}
	We compute the group $\Aut(X)/\Aut^0(X)$ in Corollary~\ref{cor_mcg} for two surfaces by using \eqref{eq_component_group}.

	First, let $X=\F_1$ be as in Example~\ref{example_F1_kernel}.
	Since $D_2=S$ is the only torus-invariant prime divisor with negative self-intersection, every element of $\Aut(\Sigma)$ fixes $u_2$ and $u_4=-u_2$.
	Hence $\Aut(\Sigma)$ has order two and is generated by the automorphism $(a,b)\mapsto(-a,a+b)$ exchanging $u_1$ and $u_3$.
	On the other hand, the partition of $\{1,2,3,4\}$ is given by $\{1,3\}$, $\{2\}$ and $\{4\}$ since $D_1=D_3=F$, $D_2=S$ and $D_4=S+F$.
	Thus $\Aut(\Sigma)=\prod_k\mathfrak S_{R_k}$, and $\Aut(X)/\Aut^0(X)$ is trivial.
	In particular, if $X$ is associated with a toric structure on $(M,\omega)$, then every symplectomorphism of $(M,\omega)$ acts trivially on $H^*(M;\Z)$ by Corollary~\ref{cor_mcg}.

	Next, let $X=\p^1\times\p^1$ with rays generated by $\pm{\bf e}_1$ and $\pm{\bf e}_2$.
	Then $\Aut(\Sigma)$ is the dihedral group of order eight.
	Since the divisors corresponding to ${\bf e}_i$ and $-{\bf e}_i$ have the same class for each $i$, the group $\prod_k\mathfrak S_{R_k}$ is generated by the reflections ${\bf e}_1\mapsto-{\bf e}_1$ and ${\bf e}_2\mapsto-{\bf e}_2$ and has order four.
	Hence $\Aut(X)/\Aut^0(X)$ has order two and is generated by the exchange of the two factors.
\end{example}

We finally discuss the conjugacy of $n$-dimensional tori in $\Ham(M,\omega)$.
Since $M$ is simply connected \cite[\S12.1]{CLS}, we have $\Symp_0(M,\omega)=\Ham(M,\omega)$ \cite{MSa}, and hence
\[
\pi_0\Symp_h(M,\omega)=\Symp_h(M,\omega)/\Ham(M,\omega).
\]

The following lemma can be obtained by combining \cite[Proposition~3.21]{Pin} with the discussion after \cite[Definition~3.5]{McDuff}.
The unitary group in the proof below also appears in \cite[Proposition~5.5]{McDuffTolman}.
We include a proof for completeness.

\begin{lemma}\label{lemma_normalizer}
	Let $T\subset\Ham(M,\omega)$ be an $n$-dimensional torus.
	If $\Psi\in\Symp_h(M,\omega)$ normalizes $T$, then $\Psi\in\Ham(M,\omega)$.
\end{lemma}

\begin{proof}
Let $\mu\colon M\to\R^n$ be a moment map of $T$ with image $\Delta$, and let $X$ be the associated smooth toric Fano variety.
Let $F_1,\ldots,F_r$ be the facets of $\Delta$.
Then the Poincar\'e dual of $\mu^{-1}(F_i)$ is the class $D_i$ of the corresponding torus-invariant prime divisor.
By \cite[Proposition~3.21]{Pin}, there is an integral affine map $\Lambda(x)=Ax+b$ with $A\in\mathrm{GL}(n;\Z)$ and $b\in\R^n$ such that $\mu\circ\Psi=\Lambda\circ\mu$.
Thus $\Lambda$ preserves $\Delta$ and permutes the facets by a permutation $\pi$ of $\{1,\ldots,r\}$.
Hence $\Psi$ maps the symplectic submanifold $\mu^{-1}(F_i)$ onto $\mu^{-1}(F_{\pi(i)})$ preserving the symplectic orientations.
Since $\Psi$ acts trivially on $H^*(M;\Z)$, we have $D_i=D_{\pi(i)}$.
Hence $\pi$ preserves each $R_k$, where $R_1,\ldots,R_s$ are the subsets defined above for $X$.

We now realize $\pi$ by a Hamiltonian diffeomorphism.
Let $K\subset T^r$ be the kernel of the homomorphism $T^r\to T^n$ induced by ${\bf e}_i\mapsto u_i$.
By Delzant's construction \cite{Delzant}, we may identify $(M,\omega)$ with a symplectic reduction of $\C^r$ by $K$ and $T$ with $T^r/K$.
To describe the action of $K$ on $\C^r$, we take the character groups of the tori in the exact sequence $1\to K\to T^r\to T^n\to1$.
Then we obtain an exact sequence
\[
0\to\mathrm{Hom}(N,\Z)\to\Z^r\to\mathrm{Hom}(K,S^1)\to0,
\]
where the first map is given by $m\mapsto(\langle m,u_1\rangle,\ldots,\langle m,u_r\rangle)$ and the second map is the restriction of characters of $T^r$ to $K$.
Comparing this sequence with \eqref{eq_divisor_sequence}, we may identify $\mathrm{Hom}(K,S^1)$ with $\Pic(X)$ so that the restriction of the $i$-th coordinate character of $T^r$ to $K$ corresponds to $D_i$.
In other words, $K$ acts on the $i$-th coordinate of $\C^r$ by the character $D_i$.
Since $D_i=D_j$ for $i,j\in R_k$, the group $K$ acts on the coordinates indexed by each $R_k$ by a common character.
Let $U(R_k)$ be the unitary group acting on the coordinates indexed by $R_k$.
Then the group $U=\prod_kU(R_k)$ preserves the standard symplectic form on $\C^r$, commutes with $K$, and preserves the moment map of $K$.
Hence the action of $U$ preserves the level set defining the symplectic reduction and descends to an action on $(M,\omega)$ by symplectomorphisms.
Since $U$ is connected, these symplectomorphisms lie in $\Symp_0(M,\omega)=\Ham(M,\omega)$.
Let $\Psi'$ be the symplectomorphism induced by the permutation matrix in $U$ which maps the $i$-th coordinate hyperplane onto the $\pi(i)$-th one.
Since the permutation matrix normalizes $T^r$, the symplectomorphism $\Psi'$ normalizes $T$.
Moreover, $\Psi'$ maps $\mu^{-1}(F_i)$ onto $\mu^{-1}(F_{\pi(i)})$.
By \cite[Proposition~3.21]{Pin} applied to $\Psi'$, there is an integral affine map $\Lambda'$ preserving $\Delta$ with $\mu\circ\Psi'=\Lambda'\circ\mu$.
Both $\Lambda$ and $\Lambda'$ permute the facets of $\Delta$ by $\pi$.
Since each vertex of $\Delta$ is an intersection of facets, $\Lambda$ and $\Lambda'$ agree on the vertices of $\Delta$.
Since $\Delta$ is $n$-dimensional, we have $\Lambda=\Lambda'$.
Hence $\mu\circ\Psi'^{-1}\Psi=\mu$, and $\Psi'^{-1}\Psi\in\Ham(M,\omega)$ by \cite[Proposition~3.21]{Pin}.
Since $\Psi'\in\Ham(M,\omega)$, we have $\Psi\in\Ham(M,\omega)$.
\end{proof}

\begin{corollary}\label{cor_ham}
	Let $(M,\omega)$ be a closed connected monotone symplectic toric manifold of dimension $2n$.
	Let $\mathcal T$ be the set of $\Ham(M,\omega)$-conjugacy classes of $n$-dimensional tori in $\Ham(M,\omega)$.
	Then conjugation induces a free and transitive action of $\pi_0\Symp_h(M,\omega)$ on $\mathcal T$.
	In particular, toric structures on $(M,\omega)$ are unique up to conjugacy in $\Ham(M,\omega)$ if and only if $\pi_0\Symp_h(M,\omega)$ is trivial.
\end{corollary}

\begin{proof}
Since $\Ham(M,\omega)$ is a normal subgroup of $\Symp(M,\omega)$, conjugation by $\Symp_h(M,\omega)$ induces an action of $\pi_0\Symp_h(M,\omega)$ on $\mathcal T$.
The action is transitive since any two $n$-dimensional tori in $\Ham(M,\omega)$ are conjugate by an element of $\Symp_h(M,\omega)$ by Theorem~\ref{thm_McDuff}.

We prove that the action is free.
Suppose that $\Psi\in\Symp_h(M,\omega)$ fixes the class of a torus $T$.
Then $\Psi T\Psi^{-1}=\Psi_1T\Psi_1^{-1}$ for some $\Psi_1\in\Ham(M,\omega)$.
Hence $\Psi_1^{-1}\Psi$ normalizes $T$ and acts trivially on $H^*(M;\Z)$.
By Lemma~\ref{lemma_normalizer}, we have $\Psi_1^{-1}\Psi\in\Ham(M,\omega)$, and hence $\Psi\in\Ham(M,\omega)$.
Thus the action is free.
\end{proof}

Note that if $\dim M=4$, then $\pi_0\Symp_h(M,\omega)$ is trivial by \cite[Corollary~4.6]{LLW}.
Hence toric structures on $(M,\omega)$ are unique up to conjugacy in $\Ham(M,\omega)$ in this case.
For $S^2\times S^2$ with two factors of equal area, this uniqueness also follows from \cite[Theorem~2]{Karshon}.


\begin{thebibliography}{CLMP2}

	\bibitem[Bat]{Batyrev} V. V. Batyrev, {\em On the classification of smooth projective toric varieties}, Tohoku Math. J. (2) {\bf 43} (1991), no. 4, 569--585.

	\bibitem[BKM]{BKM} J. Brendel, J. Kim and J. Moon, {\em On the topology of real Lagrangians in toric symplectic manifolds}, Israel J. Math. {\bf 253} (2023), no. 1, 113--156.

	\bibitem[Cas]{Cas} C. Casagrande, {\em Contractible classes in toric varieties}, Math. Z. {\bf 243} (2003), 99--126.

	\bibitem[CLMP1]{CLMPB} Y. Cho, E. Lee, M. Masuda and S. Park, {\em Unique toric structure on a Fano Bott manifold}, J. Symplectic Geom. {\bf 21} (2023), no. 3, 439--462.

	\bibitem[CLMP2]{CLMP2} Y. Cho, E. Lee, M. Masuda and S. Park, {\em $c_1$-cohomological rigidity for smooth toric Fano varieties of Picard number two}, Proc. Steklov Inst. Math. {\bf 326} (2024), 339--351.

	\bibitem[Cox1]{Cox} D. A. Cox, {\em The homogeneous coordinate ring of a toric variety}, J. Algebraic Geom. {\bf 4} (1995), 17--50.

	\bibitem[Cox2]{CoxErratum} D. A. Cox, {\em Erratum to ``The homogeneous coordinate ring of a toric variety''}, J. Algebraic Geom. {\bf 23} (2014), 393--398.

	\bibitem[CLS]{CLS} D. A. Cox, J. B. Little and H. K. Schenck, {\em Toric varieties}, Graduate Studies in Mathematics {\bf 124}, Amer. Math. Soc., Providence, RI, 2011.

	\bibitem[De]{Delzant} T. Delzant, {\em Hamiltoniens p\'eriodiques et images convexes de l'application moment}, Bull. Soc. Math. France {\bf 116} (1988), no. 3, 315--339.

	\bibitem[Dem]{Demazure} M. Demazure, {\em Sous-groupes alg\'ebriques de rang maximum du groupe de Cremona}, Ann. Sci. \'Ecole Norm. Sup. (4) {\bf 3} (1970), 507--588.

	\bibitem[Du]{Duncan} A. Duncan, {\em Twisted forms of toric varieties}, Transform. Groups {\bf 21} (2016), no. 3, 763--802.

	\bibitem[Ev]{Evans} J. D. Evans, {\em Symplectic mapping class groups of some Stein and rational surfaces}, J. Symplectic Geom. {\bf 9} (2011), no. 1, 45--82.

	\bibitem[Fa]{Fanoe} A. Fanoe, {\em Toric structures on bundles of projective spaces}, J. Symplectic Geom. {\bf 12} (2014), no. 4, 685--724.

	\bibitem[Gu]{Guillemin} V. Guillemin, {\em K\"ahler structures on toric varieties}, J. Differential Geom. {\bf 40} (1994), no. 2, 285--309.

	\bibitem[HKM]{HKM} A. Higashitani, K. Kurimoto and M. Masuda, {\em Cohomological rigidity for toric Fano manifolds of small dimensions or large Picard numbers}, Osaka J. Math. {\bf 59} (2022), no. 1, 177--215.

	\bibitem[Kar]{Karshon} Y. Karshon, {\em Maximal tori in the symplectomorphism groups of Hirzebruch surfaces}, Math. Res. Lett. {\bf 10} (2003), no. 1, 125--132.

	\bibitem[KKP]{KKP} Y. Karshon, L. Kessler and M. Pinsonnault, {\em A compact symplectic four-manifold admits only finitely many inequivalent toric actions}, J. Symplectic Geom. {\bf 5} (2007), no. 2, 139--166.

	\bibitem[LLW1]{LLWa} J. Li, T.-J. Li and W. Wu, {\em The symplectic mapping class group of $\CP^2\#n\overline{\CP^2}$ with $n\leq4$}, Michigan Math. J. {\bf 64} (2015), no. 2, 319--333.

	\bibitem[LLW2]{LLW} J. Li, T.-J. Li and W. Wu, {\em Symplectic Torelli groups of rational surfaces}, preprint, arXiv:2212.01873.

	\bibitem[Ma]{MasudaEq} M. Masuda, {\em Equivariant cohomology distinguishes toric manifolds}, Adv. Math. {\bf 218} (2008), no. 6, 2005--2012.

	\bibitem[McD]{McDuff} D. McDuff, {\em The topology of toric symplectic manifolds}, Geom. Topol. {\bf 15} (2011), no. 1, 145--190.

	\bibitem[McS]{MSa} D. McDuff and D. Salamon, {\em Introduction to symplectic topology}, 3rd ed., Oxford Graduate Texts in Mathematics {\bf 27}, Oxford University Press, Oxford, 2017.

	\bibitem[McT]{McDuffTolman} D. McDuff and S. Tolman, {\em Polytopes with mass linear functions, part I}, Int. Math. Res. Not. IMRN (2010), no. 8, 1506--1574, \href{https://doi.org/10.1093/imrn/rnp179}{doi:10.1093/imrn/rnp179}.

	\bibitem[MiS]{MS} J. W. Milnor and J. D. Stasheff, {\em Characteristic classes}, Annals of Mathematics Studies {\bf 76}, Princeton University Press, Princeton, NJ, 1974.

	\bibitem[Mo]{Moser} J. Moser, {\em On the volume elements on a manifold}, Trans. Amer. Math. Soc. {\bf 120} (1965), 286--294.

	\bibitem[Mu]{Mustata} M. Musta\c{t}\u{a}, {\em Vanishing theorems on toric varieties}, Tohoku Math. J. (2) {\bf 54} (2002), no. 3, 451--470.

	\bibitem[No]{Novikov} S. P. Novikov, {\em Topological invariance of rational classes of Pontrjagin}, Dokl. Akad. Nauk SSSR {\bf 163} (1965), no. 2, 298--300.

	\bibitem[Pi]{Pin} M. Pinsonnault, {\em Maximal compact tori in the Hamiltonian group of $4$-dimensional symplectic manifolds}, J. Mod. Dyn. {\bf 2} (2008), no. 3, 431--455.

	\bibitem[Re]{Reid} M. Reid, {\em Decomposition of toric morphisms}, in: Arithmetic and Geometry, Vol. II, Progr. Math. {\bf 36}, Birkh\"auser, Boston, MA, 1983, 395--418.

	\bibitem[Ro]{Rockafellar} R. T. Rockafellar, {\em Convex analysis}, Princeton Mathematical Series {\bf 28}, Princeton University Press, Princeton, NJ, 1970.


\end{thebibliography}
\end{document}